\documentclass[12pt]{article}
\usepackage{amsmath,amssymb,bm,amsthm,array,tikz,enumerate, braket}
\numberwithin{equation}{section}
\usetikzlibrary{positioning,graphs}
\DeclareMathOperator{\Gal}{Gal}
\DeclareMathOperator{\Spec}{Spec}

\DeclareMathOperator{\Ker}{Ker}

\newcommand{\bs}[1]{\boldsymbol{#1}}

\newtheorem{thm}{Theorem}[section]
\newtheorem{lem}[thm]{Lemma}
\newtheorem{pro}[thm]{Proposition}

\newtheorem*{maintheorem1}{Theorem \ref{mainQ}}
\newtheorem*{maintheorem2}{Theorem \ref{thm SRG}}
\newtheorem*{maintheorem3}{Theorem \ref{thm cycle}}

\theoremstyle{definition}
\newtheorem{defi}[thm]{Definition}

\allowdisplaybreaks

\title{Periodicity of quantum graph walks defined by regular graphs}
\author{Hiroto Sekido~$^{\dagger,}$\footnote{corresponding author: 
\texttt{sekido-hiroto-zk@ynu.jp}}
,\;\; Etsuo Segawa~$^\dagger$ \\
{\small ~$^\dagger$Graduate School of Environment and Information Sciences,}\\
{\small Yokohama National University, }\\
{\small Hodogaya, Yokohama 240-8501, Japan.}
}
\date{}

\begin{document}

\maketitle
\begin{abstract}
We investigate the periodicity of quantum walks induced by quantum graphs on regular graphs, focusing on the effect of a dimensionless coupling constant arising from the \(\delta\)-potential. First, we derive a spectral mapping theorem for the case where the coupling constant is uniform over all vertices, and obtain a necessary condition for periodicity on general graphs. We then establish periodicity classifications for several classes of regular graphs, including graphs whose adjacency matrices have only rational eigenvalues, strongly regular graphs, and cycle graphs. Our results show that, for the graph classes considered in this paper, the introduction of the coupling constant imposes stricter restrictions on the graphs admitting periodicity than in the Grover walk. On the other hand, we also show that the coupling constant can increase the period while preserving periodicity.
\vspace{8pt} 
\end{abstract}

\section{Introduction}
Quantum walks are the quantum mechanical counterpart of classical random walks and have been extensively studied in connection with quantum computation~\cite{Am, JK, PR} and various related fields, e.g.~\cite{Mo, Ya}. In particular, discrete-time quantum walks on graphs  exhibit a variety of distinct behaviors depending on the underlying graph. Consequently, a considerable amount of research has been devoted to characterizing graph structures through quantum-walk phenomena such as perfect state transfer~\cite{CZ,SKEG,KSYY,MSSS,MSSS2}, periodicity~\cite{YNIE,SHH,KSYY,SHK,Y2019}, effectiveness of quantum search~\cite{BW1,HZ}, graph isomorphism detection~\cite{BW}, attainment of maximum entropy~\cite{SHE}, orientability detection of graph embeddings into closed surfaces~\cite{HS}, etc. The spectral structure of the time evolution operator plays a central role in connecting the behavior of a quantum walk with the underlying graph structure, e. g.~\cite{SMT,QGW1,QGW2}. Among the various characteristic phenomena of discrete-time quantum walks, this paper focuses on periodicity, for which the influence of the spectral structure appears particularly prominently.

Periodicity is defined by the property that the time evolution operator returns to the identity after a finite number of steps. Periodicity has also been studied, for example, in connection with quantum cryptography and quantum chaos control~\cite{AC}, as well as with absolute zeta functions~\cite{JNIY}. The robustness of periodicity under perturbations has also been investigated recently~\cite{HE}. From a spectral point of view, periodicity is closely related to the fact that spectral phases are rational multiples of \(2\pi\)~\cite{PR}. For the Grover walk, this spectral characterization has led to various results on periodicity and the classification of periodic graphs~\cite{YNIE,SHK,Y2019}. In addition to determining whether a graph admits periodicity, the minimum number of steps required for the time-evolution operator to return to the identity, namely, the period, has also been studied~\cite{SHK,Yodd}. In the Grover walk, the underlying graph uniquely determines the
time-evolution operator. This raises a natural question: how does the
periodicity change when an additional parameter is introduced into the
time evolution?

One natural source of such a parameter arises from quantum graph models, where the coupling constant of the $\delta$-potential and the energy of a quantum particle naturally combine to determine the quantum dynamics. A quantum graph (e.g.~\cite{PP, SU, TU, P}) is a metric graph equipped with differential operators acting at the edges together with boundary conditions imposed at the vertices. For a finite graph $G=(V,E)$, each edge is identified with a finite interval, and a Schrödinger equation is defined in each interval. The solutions on the adjacent edges are coupled through boundary conditions at the vertices, and the resulting spectral problem can be described in terms of a bond-scattering matrix acting on the set of directed edges $A(G)$, obtained by replacing each edge of $G$ with a pair of oppositely directed edges.

Several studies have revealed close connections between quantum graphs and discrete-time quantum walks~\cite{QGW1,QGW2,SG,GK}.  The state space of this induced quantum walk is the Hilbert space $\mathbb{C}^{A(G)}$ with the standard inner product. It has been shown that stationary solutions of a quantum graph can be characterized in terms of eigenvectors associated with the eigenvalue $1$ of this corresponding quantum walk. Consequently, spectral properties of quantum graphs can be investigated within the framework of quantum walks. Furthermore, the Grover walk can be realized as a special case of this quantum walk. In particular, the combination of the coupling constant of the $\delta$-potential and the energy of a quantum particle naturally appears as a parameter characterizing the dynamics of the induced quantum walk.

In this paper, we investigate the effect of the dimensionless coupling constant $\tau={\lambda}/{k}$,
which is determined by the coupling constant $\lambda$ of the $\delta$-potential and the energy parameter $k$ of a quantum particle when these quantities are the same at every vertex. First, our analysis shows that a necessary condition for the quantum walk induced by an $l$-regular graph to be periodic is
\[
\tau=-l\tan\phi,
\quad
\phi=\operatorname{Arg}(l-i\tau)\in 2\pi\mathbb{Q}.
\]
Under this condition, we study the periodicity of the time-evolution operator $U_\tau$ determined by $G$ and $\tau$, focusing on three classes of graphs: graphs whose adjacency matrices have only rational eigenvalues, strongly regular graphs, and cycle graphs. Our main results are as follows.

\begin{maintheorem1}
Let $G$ be an $l$-regular graph whose adjacency matrix has only rational eigenvalues. For a dimensionless coupling constant $\tau =-l \tan\phi \neq0$,  where $\phi=\mathrm{Arg}(l - i\tau)\in 2\pi \mathbb{Q}$, set $U_{\tau}= U_{\tau}(G,\tau)$. Then $U_{\tau}$ is  periodic, if and only if $G$ is $(2l, l, 0, l)$-SRG, that is, $G$ is a regular bipartite graph $K_{l, l}$. 
\end{maintheorem1}
There are many well-known examples of regular graphs whose adjacency matrices have only rational eigenvalues, including complete graphs, hypercubes~\cite{HC}, Hamming graphs and Johnson graphs~\cite{Y2019}. Thus, the above result gives a strong restriction on periodicity for a broad class of regular graphs.

\begin{maintheorem2}
Let $G$ be a strongly regular graph $(n, l, \nu, \mu)$-SRG. For a dimensionless coupling constant $\tau =-l \tan\phi \neq0$,  where $\phi=\mathrm{Arg}(l - i\tau)\in 2\pi \mathbb{Q}$, set $U_{\tau}= U_{\tau}(G,\tau)$. Then $U_{\tau}$ is  periodic, if and only if 
$G$ is $(2l, l, 0, l)$-SRG, that is, $G$ is a regular bipartite graph $K_{l, l}$.
\end{maintheorem2}

For the Grover walk, it is known that the periodic $(n, l, \nu, \mu)$-strongly regular graphs are precisely those with parameters
\[
(2l,l,0,l),\qquad
(3\nu,2\nu,\nu,2\nu),\qquad
(5,2,0,1)
\]
~\cite{YNIE}. Hence, the above result shows that the introduction of the coupling constant $\tau$ imposes a further restriction on the class of strongly regular graphs that admit periodicity.

\begin{maintheorem3}
    Let $G$ be a cycle graph $C_n$. For a dimensionless coupling constant $\tau =-2 \tan\phi\neq0$,  where $\phi=\mathrm{Arg}(2 - i\tau)\in 2\pi \mathbb{Q}$, set $U_{\tau}= U_{\tau}(G,\tau)$. Then $U_{\tau}$ is  periodic, if and only if either $n=4$, or $n=8$ and $\tau=\pm 2$.
\end{maintheorem3}
For the Grover walk, every cycle graph is periodic~\cite{SHH}. Thus, as in the case of strongly regular graphs, the introduction of the coupling constant $\tau$ imposes a further restriction on the class of cycle graphs admitting periodicity.
These results show that the class of graphs admitting periodicity is more restricted than in the Grover walk. On the other hand, the introduction of $\tau$ can increase the period of a graph that remains periodic. Thus, the parameter $\tau$ has two distinct effects on periodicity: it restricts the occurrence of periodicity while allowing longer periods. Comparisons between the Grover walk and the quantum walk with the coupling constant $\tau$ are summarized in Table~\ref{tab:examples}.

\begin{table}[htbp]
 \begin{center}
   \caption{Comparisons between periodic Grover walks and $\tau$-parameterized walks; $\tau =-l \tan\phi \neq0$,  where $\phi=\mathrm{Arg}(l - i\tau)\in 2\pi \mathbb{Q}$.}
\label{tab:examples}
  \begin{tabular}{|l|c|c|} \hline
     & Grover walks & $\tau$-parameterized  \\
     & & walks \\ \hline
    $l$-regular graphs with & - & $(2l, l, 0, l)$-SRG \\ 
     rational adjacency eigenvalues &  & \\ \hline
    Strongly regular graphs & $(2l, l, 0, l)$-SRG, & $(2l, l, 0, l)$-SRG\\   & $(3\nu, 2\nu, \nu, 2\nu)$-SRG, &\\   & $(5, 2, 0, 1)$-SRG &\\ \hline
    Cycle graphs $C_n$ & All cycle graphs $C_n$&$C_4$, \\
    & &$C_8$ only for $\tau=\pm2$ \\ \hline
  \end{tabular}
 \end{center}
\end{table}

The remainder of this paper is organized as follows. In Section 2, we introduce the necessary definitions and preliminary results on quantum walks and algebraic integers. In Section 3, we present several lemmas and prove the main results. In Appendix A, we provide proofs of the auxiliary lemmas used throughout the paper. In Appendix B, we give a proof of the spectral mapping theorem, which plays a central role in the main results of this paper.

\section{Preliminaries}

\subsection{Graphs}

Let $G=(V, E)$ be a finite, simple, connected, and undirected graph with a vertex set $V$ and an edge set $E$. 
For $x, y \in V$, let $xy$ denote the \emph{directed} edge $(x,y) \in V \times V$ from $x$ to $y$. 
Also, define $\mathcal{A}=\mathcal{A}(G)$ as the set $\{ xy, yx \mid \{x,y\} \in E\}$. 
Let $a=xy \in \mathcal{A}$ be a directed edge.
Let $a^{-1}$ denote the directed edge $yx$.
Let $o(a)$ and  $t(a)$ be the \emph{origin} $x$ and \emph{terminus} $y$ of $a$, respectively. The \emph{degree} of a vertex $x \in V$ for a graph $G$ is written as $\deg x$. The \emph{adjacency matrix} $M=M(G)\in \mathbb{C}^{V\times V}$ of a graph $G$ is defined by
\[M_{x, y}=\begin{cases}
1 & \{x, y\}\in E, \\
0 &\text{otherwise}. 
\end{cases}\]
We define the \emph{degree matrix} $D=D(G) \in \mathbb{C}^{V\times V}$ as $D_{x, y}=(\deg x)\delta_{x, y}$, where $\delta_{x, y}$ is Kronecker's delta. Define the \emph{discriminant matrix} $T=T(G) \in \mathbb{C}^{V\times V}$ by
\[
T=D^{-\frac{1}{2}}MD^{-\frac{1}{2}}.
\]
We note that $T$ is isomorphic to the transition matrix of the isotropic random walk on $G$, that is, 
\begin{align}\label{RWbyT}
D^{-\frac{1}{2}}TD^{\frac{1}{2}} =D^{-1}M.
\end{align}
The following lemma describes the eigenvalues of $T$ on regular graphs.

\begin{lem}[\cite{5K}]\label{regularT}
    Let $G$ be a $l$-regular graph and let $M=M(G)$ and $T=T(G)$ be the adjacency matrix and the discriminant matrix, respectively. Then we have $T=\frac{1}{l}M$. Therefore, the absolute value of the eigenvalues of $T$ does not exceed $1$.
\end{lem}

\subsection{Strongly regular graphs}
\begin{defi}
A strongly regular graph $SRG(n, l, \nu, \mu)$ with parameters $n$, $l$, $\nu$, and $\mu$ is a non-complete $l$-regular graph with $n$ vertices such that every two adjacent vertices have $\nu$ common neighbors and every two non-adjacent vertices have $\mu$ common neighbors.  
\end{defi}

The four parameters $n$, $l$, $\nu$, and $\mu$ cannot be chosen independently. In particular, they satisfy
\begin{align} 
(n-l-1)\mu = l(l -\nu-1). \label{4para}
\end{align}
Note that the parameters satisfy $n \geq 2$, $1 \leq l \leq n-2$, $0 \leq \nu \leq l-2$, and
$1 \leq \mu \leq l$.



It is well known that a graph is strongly regular if and only if it has at most three distinct eigenvalues. A graph with exactly two distinct eigenvalues is necessarily the complete graph $K_n$. Hence, every non-complete strongly regular graph has exactly three distinct eigenvalues, which are given in terms of the parameters as follows.

\begin{lem}[\cite{BH}]\label{SRG}
     Let $G$ be a non-complete $SRG(n, l, \nu, \mu)$. Then the two eigenvalues $\sigma_{\pm}$ of $M(G)$ other than the largest eigenvalue $l$ are
\begin{align*}
    \sigma_{\pm} 
    = \frac{\nu-\mu \pm \sqrt{(\nu-\mu)^2 + 4(l-\mu)}}{2}.
\end{align*}
Moreover, the eigenvalues $\sigma_{\pm}$  satisfy
 \begin{align}
     \begin{cases} \label{watoseki}
     \sigma_{+} + \sigma_{-} =\nu -\mu, \\ \sigma_{+}\sigma_{-} =\mu - l.
     \end{cases}
 \end{align}
\end{lem}

\subsection{Grover walks with a dimensionless coupling constant}

In this section, we consider a quantum graph walk with wave number, the coupling constant of the delta potential, and an edge length~\cite{SFRH, QGW2, GK}. Let $G = (V, E)$ be a graph. The wave number $k\in \mathbb{R}$ governs the propagation of the wave along each edge, the coupling constant of the delta potential $\lambda_v\in \mathbb{R}$ determines the boundary conditions at the vertex $v \in V(G)$, and the length $L_e\in \mathbb{R}$ of the edge $e \in E(G)$ specifies the metric structure of the underlying graph $G$. 

Throughout this paper, we assume that the vertex coupling constant and the edge length are uniform, namely,
\[
\lambda_v=\lambda \quad (v\in V(G)),\qquad
L_e=L \quad (e\in E(G)),
\]
and that 
\[
kL\in 2\pi\mathbb{Z}.
\]
In what follows, we refer to 
$\tau:=\lambda/k$ as the \emph{dimensionless coupling constant}. The relation between this quantum walk and quantum graphs is discussed in Section 2.4.

We now define the quantum walk with a dimensionless coupling constant, as considered in this paper.
\begin{defi}[Grover walks with  a dimensionless coupling constant]
    Let $G$ be a graph, and let $\tau$ be a dimensionless coupling constant.
    \begin{itemize}
        \item Total state space: $\mathbb{C}^{\mathcal{A}}$ with the standard inner product.
        \item Initial state: $\|\varPsi_0 \| = 1$
        \item Time evolution: $\varPsi_t \in \mathbb{C}^{\mathcal{A}}$ given by 
        \[
        \varPsi_t = U_{\tau}\varPsi_{t-1} \quad (t=1, 2, \dots).
        \] 
    \end{itemize}
    Here, $U_{\tau}=U_{\tau}(G,\tau)$ is defined by 
    \[
    (U_{\tau})_{e,f} 
= \frac{2}{\deg t(f)+i\tau} \delta_{o(e), t(f)} - \delta_{e,f^{-1}}.
    \]
\end{defi}

We next introduce several operators.
These operators are used to establish the spectral mapping theorem in the next subsection. The \emph{shift matrix} $S = S(G) \in \mathbb{C}^{\mathcal{A} \times \mathcal{A}}$
is defined by 
\[
(S)_{e, f} = \begin{cases}
    1 & f=e^{-1}, \\
    0 & \text{otherwise}.
\end{cases}
\]  
Clearly,
$S^2 = I.$
The \emph{boundary matrix} $K = K(G) \in \mathbb{C}^{V \times \mathcal{A}}$ is defined by
\[
(K)_{x,e} = \begin{cases}\frac{1}{\sqrt{\deg x}} & x=t(e), \\
0 & \text{otherwise}.
\end{cases}
\]
By directly calculating the entries based on the definition of matrix multiplication, it follows that
$KK^* = I$ and $KSK^* =T$.
Moreover, the boundary matrix can be written as 
\begin{align}\label{boundary}
K=\bigoplus_{j \in V(G)} \left(\sum_{m \in N(j)}\bra{\boldsymbol a_{m\to j}}
\right),
    \end{align}
    where
\[
\ket{\boldsymbol a_{m\to j}}
=
\frac{1}{\sqrt{\deg j}}
\ket{\boldsymbol e_{m\to j}},
\]
and $\ket{\boldsymbol e_{m\to j}}$ denotes the canonical
basis vector of $\mathbb C^{\mathcal A}$ indexed by the
directed edge $mj \in \mathcal{A}$.
That is,
\[
\braket{\boldsymbol a_{m'\to j'}|
\boldsymbol a_{m\to j}}
=
\begin{cases}
\frac{1}{\deg j} & m'=m,\ j'=j,\\
0 & \text{otherwise}.
\end{cases}
\]
The \emph{coin matrix} $C_\tau = C_\tau(G, \tau) \in \mathbb{C}^{\mathcal{A}\times\mathcal{A}}$ is defined by
 \[
    (C_{\tau})_{e,f} 
= \frac{2}{\deg t(f)+i\tau} \delta_{t(e), t(f)} - \delta_{e,f}.
    \]
    Then, the time evolution matrix $U_{\tau} = U_{\tau}(G,\tau) \in \mathbb{C}^{\mathcal{A} \times \mathcal{A}}$ can be written 
as 
\begin{align*}
U_{\tau} = SC_\tau.
\end{align*} 
When $\tau= 0$, the quantum walk defined by $U_{0}$ is called the \emph{Grover walk}.
Note that if $G$ is an $l$-regular graph, then the coin matrix  can be written 
as 
\begin{align}\label{coin}
C_{\tau}=\frac{2l}{l+i\tau}K^*K-I.
\end{align}
Hereafter, we refer to  quantum graph walks as \emph{QGW}.

\subsection{Relation to quantum graph}
We explain the physical meaning of the dimensionless coupling constant $\tau$. 
To this end, we review the relation of this quantum walk model to the following quantum graph~i.e., \cite{SFRH,BK}, which gives a stationary Schr{\"o}dinger equation on the metric graph. 
We consider a metric graph in which each arc has Euclidean length $L$. Each arc is regarded as a wire with length $L$, and each vertex is the junction. 
Then, the total state space is roughly denoted by $\{\psi\in \mathbb{C}^{A\times [0,L]}\;|\;\psi(e,x)=\psi(e^{-1},L-x) \text{ for any $e\in A$ and $x\in[0,L]$}\}$. 
The pair $(e,x)\in A\times [0,L]$ represents the point  at the Euclidean distance $x$ from $o(e)$ along the arc $e \in \mathcal{A}$. 
In the literature on quantum graphs, the wave function on each wire satisfies the stationary Schr\"odinger equation
\begin{equation}\label{eq:schro}
\left(-i\frac{\partial}{\partial x} + A_{\mathrm{mag}}(e)\right)^2\bs{\varphi}(e,x)
=
k^2\bs{\varphi}(e,x), 
\end{equation}
where $A_{\mathrm{mag}}(e)$ represents the magnetic vector potential in the arc $e$, and $k^2$ is the energy of the plane wave.
The function $A_{\mathrm{mag}}$ is a one-form, that is,  a function $A_{\mathrm{mag}} : \mathcal{A} \to \mathbb{R}$ such that $A_{\mathrm{mag}}(e^{-1}) = -A_{\mathrm{mag}}(e)$. A cycle passing through an edge $e \in \mathcal{A}$ acquires a magnetic flux $A_{\mathrm{mag}}(e)$.
 
The parameter $\lambda$ is introduced through the boundary conditions at the vertices, where it represents the strength of the delta potential.
A typical boundary condition at each vertex $u\in V$ is given by

\begin{enumerate}
\item Continuity: 
for $e_1,e_2,\dots,e_s\in \mathcal{A}$ with $o(e_j)=u$, 
\[\bs{\varphi}(e_1,0)=\bs{\varphi}(e_2,0)=\cdots=\bs{\varphi}(e_s,0).\] 
\item Current conservation: setting $s_u=\bs{\varphi}(e,0)$ with $o(e)=u$,  
\[ \sum_{o(e)=u}\left(-i\frac{\partial}{\partial x} + A_{\mathrm{mag}}(e)\right)\bs{\varphi}(e,x)\bigg|_{x=0}=-i\lambda s_u. \]
\end{enumerate}
The parameter $\lambda \in \mathbb{R}$ is the coupling constant of the delta potential controlling the scattering of the plane wave at each junction. 
A general solution of  (\ref{eq:schro}) with the condition $\bs{\varphi}(e,x)=\bs{\varphi}(e^{-1},L-x)$ can be described by using two constants $\gamma_e,\gamma_{e^{-1}}\in \mathbb{C}$ such that  
\begin{equation}\label{eq:sol}
\bs{\varphi}(e,x) =\gamma_e\exp[{-i(k+A_{\mathrm{mag}}(e))x}]+\gamma_{e^{-1}}\exp[{-i(k+A_{\mathrm{mag}}(e^{-1}))(L-x)}]. 
\end{equation}
Therefore, the sequence $\{\gamma_e\}_{e\in \mathcal{A}}$ is isomorphic to the solution of this stationary Schr{\"o}dinger equation. 
By inserting this expression into the boundary conditions (1) and (2), the sequence $\{\gamma_e\}_{e\in \mathcal{A}}$ is characterized by $U_\tau$ as follows, which is the relation to our quantum walk: 
\begin{pro}[\cite{QGW1,QGW2,GK}]
Set $\bs{\gamma}\in \mathbb{C}^\mathcal{A}$ with $\gamma(e)=\gamma_e$ ($e\in \mathcal{A}$) in (\ref{eq:sol}). If  $\tau=\lambda/k$, $kL=2n\pi$ ($n=1,2,\dots$), and $A_{\mathrm{mag}}(e)= 0$ for every $e \in \mathcal{A}$, then $\bs{\gamma}$ must satisfy
\[ U_\tau \bs{\gamma} = \bs{\gamma}. \]
\end{pro}

\subsection{Periodicity and  spectral mapping theorem}
In this subsection, we  introduce the notion of periodicity and establish the spectral mapping theorem for a quantum graph walk defined in the previous subsection. Let $\varPsi_0 \in \mathbb{C}^\mathcal{A}$ be an initial state of a quantum graph walk.
Then, the state $\varPsi_t$ at time $t$ is expressed as $\varPsi_t= U_{\tau}^t\varPsi_0$. 
If there exists $m \in \mathbb{N}$ such that $U_{\tau}^m=I$, then we say that $U_{\tau}$ is $m$-\emph{periodic},  and the minimum $m$ is \emph{period}. Periodicity can also be characterized in terms of the eigenvalues of $U_{\tau}$ as follows.

\begin{lem}[{\cite[Lemma~5.3]{SHH}}] \label{thm:SMT}
Let $G$ be a graph, and let $\tau$ be a dimensionless coupling constant. Set $U_{\tau}= U_{\tau}(G,\tau)$. 
Then, $U_{\tau}$ is periodic  if and only if there exists $m \in \mathbb{N}$ such that $\sigma^m=1$ for any $\sigma \in \Spec(U_{\tau})$.
\end{lem}
In this paper, we investigate the periodicity of quantum graph walks associated with regular graphs. The following proposition is a key tool in our analysis. The proof is omitted here and is provided in Appendix~B. We first introduce the matrix and subspace used to formulate the spectral mapping theorem for QGWs. Let $B$ be the matrix defined by
\[
B=[K^* \, SK^*]
\in
\mathbb{C}^{|\mathcal{A}(G)|\times 2|V(G)|}.
\]
Moreover, let $\mathcal{L} = \operatorname{Im}B$, and let its orthogonal complement be $\mathcal{L}^{\perp}$. $\mathrm{Arg}(z)$ denotes the principal value of the argument of $z$ in 
    $(-\pi,\pi]$. The spectral mapping theorem for QGWs is then given as follows.

\begin{pro}\label{SMT2}
    Let $G$ be an $l$-regular graph, and let $\tau \neq 0$ be a dimensionless coupling constant. Set $\phi = \phi(G,\tau)=\mathrm{Arg}(l-i\tau)$. The multiset of eigenvalues of the time evolution matrix $U_{\tau}
    =U_{\tau}(G,\tau)$ is expressed as follows. 
\[
\begin{aligned}
\operatorname{Spec}(U_\tau|_{\mathcal L})
={}&
\left\{
e^{i\{-\phi\pm\arccos(\sigma_T\cos\phi)\}}
\mid
\sigma_T\in\operatorname{Spec}(T),\
\sigma_T\neq\pm1
\right\}\\
&\cup
\{e^{-2i\phi}\mid1\in\operatorname{Spec}(T)\}\\
&\cup
\{-e^{-2i\phi}\mid-1\in\operatorname{Spec}(T)\},
\end{aligned}
\]

\[
\Spec(U_\tau|_{\mathcal{L}^{\perp}})=
\begin{cases}
    \left\{1 \right\} & \text{$G$ is an odd unicyclic graph,}\\
    \emptyset  & \text{$G$ is a tree,} \\
    \left\{\pm1 \right\} & \text{otherwise.}
\end{cases}
\]
Moreover, 
\[
\ker (U_\tau|_{\mathcal{L}} - \sigma I)
=
\left\{
B\begin{bmatrix}
        f \\
        -\sigma f
    \end{bmatrix} 
\mid
f \in \ker (T - \sigma_T I)
\right\},
\]

\[
\ker (U_\tau|_{\mathcal{L}^{\perp}} \mp I)
=
\mathcal{C}_{\pm},
\]
where
\[
\mathcal{C}_{\pm} = \ker K \cap \ker\left(
S \pm I
\right),
\]
with 
\[
\begin{cases}
    \dim \mathcal{C}_+ 
    =
    |E| - |V| +1, \\
    \dim \mathcal{C}_- 
    =
    |E| - |V| + \dim \Ker (T + I).
\end{cases}
\]
\end{pro}

\subsection{Algebraic integers and cyclotomic fields}

In this section, 
we review several fundamental properties of algebraic integers, cyclotomic fields, and Galois groups that will be used in our analysis of periodicity.
A complex number $\alpha$ is said to be an \emph{algebraic integer}
if there exists a monic polynomial $p(x) \in \mathbb{Z}[x]$ such that $p(\alpha) = 0$. 
Moreover, there exists a unique monic irreducible polynomial $p_\alpha(x)\in\mathbb{Z}[x]$ satisfying $p_\alpha(\alpha)=0$. This polynomial is called the \emph{$\mathbb{Q}$-minimal polynomial} of $\alpha$. If complex numbers $\alpha$ and $\beta$ share the same $\mathbb{Q}$-minimal polynomial,
they are said to be \emph{ conjugate} over $\mathbb{Q}$,
or we say that $\beta$ is a \emph{conjugate} of $\alpha$ over $\mathbb{Q}$. In general, if a complex number $\alpha$ is a root of a $\mathbb{Q}$-coefficient polynomial $p_\alpha(x)$ of degree $s$,
then all conjugates $\alpha_1, \dots, \alpha_s$ over $\mathbb{Q}$ of $\alpha$ are roots of $p(x)$.
This implies that the multiplicities of $\alpha_1, \dots, \alpha_s$ as the roots of  $p(x)$ are equal.
Each of the conjugates $\alpha_1,\dots,\alpha_s$ is also an algebraic integer. Let $\Omega$ denote the set of all algebraic integers. It is well known that $\Omega$ forms a ring and satisfies
\begin{align}\label{OQZ}
\Omega\cap\mathbb{Q}=\mathbb{Z}.
\end{align}

We now examine the relationship between periodicity and algebraic integers. By Lemma~\ref{thm:SMT}, QGW is $m$-periodic if and only if every eigenvalue $\sigma$ of its time evolution matrix is a root of the monic polynomial $x^{m}-1$. Therefore, every eigenvalue of a periodic QGW is an algebraic integer and can be written as $\sigma=\zeta_{m}^j=e^{2\pi i j/m} $ for some $j\in\mathbb{Z}$.
Therefore, in order to analyze the properties of the eigenvalues of periodic QGWs, we introduce some terminology from field theory and review the properties of cyclotomic fields and their Galois groups.

Let $L$ and $K$ be fields.
We denote $L \supset K$ by $L/K$ and say that it is a \emph{field extension}. It is well known that the field extension
$\mathbb{Q}(\zeta_n)/\mathbb{Q}$ is a \emph{Galois extension}.
Although we do not discuss the definition of a Galois extension in detail, we only need the following basic notion. The set of all automorphisms of $\mathbb{Q}(\zeta_n)$ that do not change any elements of $\mathbb{Q}$ is a group with respect to the composition of maps. We call the group the \emph{Galois group} of $\mathbb{Q}(\zeta_n) / \mathbb{Q}$ and denote it by $\Gal(\mathbb{Q}(\zeta_n)/\mathbb{Q})$.

\begin{lem} [{\cite[Corollary~5.1.8]{Gal}}]  \label{kyoyaku}
Let $\alpha \in \mathbb{Q}(\zeta_n)$. Then, the following are equivalent.
\begin{enumerate}[(1)]
    \item $\beta \in \mathbb{Q}(\zeta_n)$ is a conjugate of $\alpha$ over $\mathbb{Q}$. \label{kyoyaku:1}
    \item There exists $f \in \Gal(\mathbb{Q}(\zeta_n)/\mathbb{Q})$ such that $f(\alpha)=\beta$. \label{kyoyaku:2}
\end{enumerate}
\end{lem}

Next, we describe the Galois group $\Gal(\mathbb{Q}(\zeta_n)/\mathbb{Q})$. 
Let $n \geq 2$ be an integer.
Let $(\mathbb{Z}/n\mathbb{Z})^{\times}$ be the set of units of $\mathbb{Z}/n\mathbb{Z}$.
For each $a \in (\mathbb{Z}/n\mathbb{Z})^{\times}$, we write $\sigma_a$ for the automorphism of $\mathbb{Q}(\zeta_n)$ such that
\begin{align*}
    \sigma_a(\zeta_n) = \zeta_n^a.
\end{align*}
We note that elements of Galois groups are ring homomorphisms that do not change the elements of $\mathbb{Q}$,
so they are defined by specifying only the image of the generators.
It is known that
\[
\Gal(\mathbb{Q}(\zeta_n)/\mathbb{Q})= \{ \sigma_a \mid a \in (\mathbb{Z}/n\mathbb{Z})^{\times} \}.
\]
The order of this group is given by
\[
\left|\Gal(\mathbb{Q}(\zeta_n)/\mathbb{Q})\right|
=
|(\mathbb{Z}/n\mathbb{Z})^\times|
=
\varphi(n),
\]
where $\varphi(n)$ denotes \emph{Euler's totient function}. The $n$-th cyclotomic polynomial is defined by
\[
\Phi_n(x)=\prod_{a\in(\mathbb{Z}/n\mathbb{Z})^\times}(x-\zeta_n^a),
\]
and its degree is equal to $\varphi(n)$.

\begin{lem}\label{vphi}
Let \(m,n\) be positive integers, and let \(p\) be a prime. Then the following holds:
\begin{enumerate}
\item If \(\gcd(m,n)=1\), then
\[
\varphi(mn)=\varphi(m)\varphi(n).
\]
\item For any integer \(k\ge1\),
\[
\varphi(p^k)=p^{k-1}(p-1).
\]
\end{enumerate}
\end{lem}
Remark that, for \(n>2\), the Euler totient function satisfies
\[
\varphi(n)\equiv 0 \pmod 2.
\]

\begin{lem}\label{Phi}
    Let $\Phi_n(x)$ be the $n$-th cyclotomic polynomial. Then
\[
\Phi_n(0)=1
\]
    for every $n\ge 2$, and
\[
\Phi_n(1)=
\begin{cases}
p & n=p^k \text{ for some prime } p \text{ and } k\ge1,\\
1 & \text{otherwise}.
\end{cases}
\]
\end{lem}

Next, we introduce a norm from $\mathbb{Q}(\zeta_n)$ to $\mathbb{Q}$. The values of cyclotomic polynomials are closely related to the norm.

\begin{defi}[A norm from $\mathbb{Q}(\zeta_n)$ to $\mathbb{Q}$ ]\label{defi norm}
    For $\alpha \in \mathbb{Q}(\zeta_n)$, the norm $N(\alpha)=N_{\mathbb{Q}(\zeta_n)/\mathbb{Q}}(\alpha)$ of $\alpha$ from $\mathbb{Q}(\zeta_n)$ to $\mathbb{Q}$ is defined by 
    \[
    N(\alpha)=\prod_{\sigma \in \Gal(\mathbb{Q}(\zeta_n)/\mathbb{Q})} \sigma(\alpha).
    \]
\end{defi}

Since every conjugate of an algebraic integer is also an algebraic integer and the set of all algebraic integers forms a ring, the definition of the norm implies that the norm of an algebraic integer is again an algebraic integer.  Moreover, from the definition of the norm, we obtain the multiplicative property
\begin{align}\label{normr}
N(r)=r^{\varphi(n)}
\end{align}
for $r\in \mathbb{Q}$, and
\begin{align}\label{norm}
N(\alpha\beta)=N(\alpha)N(\beta)
\end{align}
for any $\alpha,\beta\in\mathbb{Q}(\zeta_n)$. The following lemma on the value of the norm follows immediately from Lemma~\ref{Phi} and the definition of the cyclotomic polynomial.  The proof is deferred to Appendix~A.

\begin{lem}\label{keylemma}
For $\alpha \in \mathbb{Q}(\zeta_n),$ let $N(\alpha)= N_{\mathbb{Q}(\zeta_n)/\mathbb{Q}}(\alpha)$ be the norm from $\mathbb{Q}(\zeta_n)$ to $\mathbb{Q}$. Then we have
\[
N(\zeta_n)=(-1)^{\varphi(n)}
\]
    for every $n\ge 2$, and
\[
N(1+\zeta_n)=
\begin{cases}
p & n=2p^k \text{ for some prime } p, \text{ and } k\ge1,\\
1 & \text{otherwise}
\end{cases}
\]
for every $n\geq 3$,
\end{lem}
Note that since   $\zeta_n, \zeta_n^j$ are
conjugate over $\mathbb{Q}$ for $j \in (\mathbb{Z}/n\mathbb{Z})^{\times}$,
from Definition~\ref{defi norm}, we have 
\[
N(q(\zeta_n^j)) = N(q(\zeta_n)), 
\]
for any polynomial $q(x) \in \mathbb{Q}[x].$ 
Moreover, we describe a Lemma of a relation between norms associated with different field extensions.

\begin{lem}\label{Chinese}
Let $m_1,m_2$ be positive integers such that
$\gcd(m_1,m_2)=1$.
Define 
\[
N=N_{\mathbb Q(\zeta_{m_1m_2})/\mathbb Q},
\qquad
N'=N_{\mathbb Q(\zeta_{m_1})/\mathbb Q}.
\]
Then, for every polynomial $q(x)\in\mathbb Q[x]$,
\[
N\!\left(q(\zeta_{m_1})\right)
=
N'\!\left(q(\zeta_{m_1})\right)^{\varphi(m_2)}.
\]
\end{lem}

The proof is given in Appendix~A.

\section{Periodicity}
In this section, we work under the assumptions of Proposition~\ref{SMT2} and investigate  the periodicity of $U_{\tau}=U_{\tau}(G,\tau)$. 
First, we derive a necessary condition on the dimensionless coupling constant $\tau$ for the periodicity of quantum graph walks on general graphs.
Then, we derive the  conditions under which graphs whose eigenvalues are all rational, strongly regular, and cycle graphs are periodic for $\tau$.


\subsection{Necessary condition on the dimensionless coupling constant $\tau$}

We first present  a proposition on the effect of $\tau$ on periodicity.

\begin{lem} \label{theta_tau}
    Let $G$ be an $l$-regular graph, and let $\tau \neq 0$ be a dimensionless coupling constant. Set $\phi = \phi(G,\tau)=\mathrm{Arg}(l-i\tau)$. Define  $U_{\tau}=U_{\tau}(G, \tau)$. If $U_{\tau}$ is periodic, then  $\phi\in 2\pi \mathbb{Q}$. 
\end{lem}

\begin{proof}

By Proposition~\ref{SMT2},
    \[
    e^{-2i\phi} \in \Spec(U_{\tau}).
    \]
      Since $U_{\tau}$ is periodic, there exists $m \in \mathbb{N}$ such that 
    \[
    e^{-2mi\phi}=1
    \]
    by Lemma~\ref{thm:SMT}.
    Thus, 
    \[
    2m\phi \in 2\pi \mathbb{Z},
    \]
    which implies $\phi \in 2\pi \mathbb{Q}$.
\end{proof}
To describe the possible values of $\tau$ that meet the necessary condition in Lemma~\ref{theta_tau}, we rewrite the relation between $\tau$ and $\phi$.
Writing \(l-i\tau\) in polar form, we obtain the following.
\[
l-i\tau=\sqrt{l^2+\tau^2}\,e^{i\phi},
\]
which immediately yields
\[
\tau=-l\tan{\phi}.
\]
Moreover, if $U_{\tau}$ is periodic, then its period is a multiple of
\[
\frac{m_a}{\gcd(m_a,2)},
\]
where $\phi=2\pi\frac{m_b}{m_a}$ with $\gcd(m_a,m_b)=1$.

\begin{lem}\label{periodicity}
    Let $G$ be an $l$-regular graph. For a dimensionless coupling constant $\tau =-l \tan\phi \neq0$,  where $\phi=\mathrm{Arg}(l - i\tau)\in 2\pi \mathbb{Q}$, set $U_{\tau}= U_{\tau}(G,\tau)$. Then $U_{\tau}$ is periodic if and only if  there exists $m \in \mathbb{N}$ such that \[e^{\pm mi \arccos(\sigma_T \cos{\phi})}=1\] for any $\sigma_T \in \Spec(T)\setminus\{\pm1\}$.
\end{lem}

\begin{proof}
    By Lemma~\ref{thm:SMT}, $U_\tau$ is periodic if and only if there exists $m\in\mathbb N$ such that every $\sigma\in\Spec(U_\tau)$ satisfies $\sigma^m=1$.
    Here, \begin{align*}
\Spec(U_{\tau})\setminus\{\pm1\}= \Big\{ e^{i\{-\phi\pm \arccos{(\sigma_T\cos{\phi})} \}} \mid \sigma_T \in \Spec(T), \sigma_T \neq \pm 1 \Big\} 
\cup \{\pm e^{-2i\phi}\}
\end{align*} by Proposition~\ref{SMT2}. 

By the periodicity of $U_\tau$, there exists $m_0\in\mathbb{N}$
such that every eigenvalue of $U_\tau$ is an $m_0$-th root of unity.
On the other hand, by the assumption $\phi\in 2\pi\mathbb{Q}$,
there exists $m_1\in\mathbb{N}$ such that
\[
\left(\pm e^{-i\phi}\right)^{m_1}=1.
\]
Let $m=\operatorname{lcm}(m_0,m_1)$. Then every eigenvalue
of $U_\tau$ is an $m$-th root of unity, and
\[
\left(\pm e^{-i\phi}\right)^m=1.
\]
Therefore,
\[
\left(
e^{i\{-\phi\pm\arccos(\sigma_T\cos\phi)\}}
\right)^m
=
e^{\pm mi\arccos(\sigma_T\cos\phi)}.
\]
Thus, the condition that every eigenvalue of $U_\tau$ is an
$m$-th root of unity is equivalent to
\[
e^{\pm mi\arccos(\sigma_T\cos\phi)}=1
\]
for any $\sigma_T\in\operatorname{Spec}(T)\setminus\{\pm1\}$.

\end{proof}

In what follows, we investigate graphs in each graph class whose spectra satisfy the condition in Lemma~\ref{periodicity}.

\subsection{Periodicity of graphs whose eigenvalues are all rational}

In this subsection,  we consider graphs whose adjacency matrices have only rational eigenvalues.
Such graphs are well known; examples include complete graphs, hypercubes~\cite{HC}, Hamming graphs, and Johnson graphs~\cite{Y2019}.

\begin{thm}\label{mainQ}
Let $G$ be an $l$-regular graph whose adjacency matrix has only rational eigenvalues. For a dimensionless coupling constant $\tau =-l \tan\phi \neq0$,  where $\phi=\mathrm{Arg}(l - i\tau)\in 2\pi \mathbb{Q}$, set $U_{\tau}= U_{\tau}(G,\tau)$. Then $U_{\tau}$ is periodic if and only if $G$ is $(2l, l, 0, l)$-SRG, that is, $G$ is a regular bipartite graph $K_{l, l}$. 
\end{thm}

\begin{proof}
        ($\Rightarrow$): By Lemma~\ref{regularT}, the eigenvalues of $T=T(G)$ are given as follows. 
    \[
    \Spec(T) = \left\{\frac{\sigma}{l} \mid \sigma \in \Spec(M)\right\}.
    \]
    Let $m_a$ and $m_b$ be coprime 
    integers such that
    \[
    \phi
    =2\pi\frac{m_b}{m_a}.
    \]
    Note that because of  $l\ge 1$ and $\tau\neq 0$, we have $m_a\neq 1, 2,4$.
 From Lemma~\ref{periodicity},
if $U_\tau$ is periodic, then  there exists $m\in\mathbb{N}$ that satisfies
\[
\left(
e^{
\pm i\arccos\left(
\frac{\sigma}{l}
\cos\frac{2\pi m_b}{m_a}
\right)}
\right)^m=
1.
\]
Therefore, letting $\Omega$ denote the set of algebraic integers, we have
    \[
    e^{\pm i \arccos(\frac{\sigma}{l}\cos\frac{2\pi m_b}{m_a})}
    \in \Omega.
    \]
    Since $\Omega$ is a ring, we obtain
    \begin{align*}
        e^{ i \arccos(\frac{\sigma}{l}\cos\frac{2\pi m_b}{m_a})} 
        +
        e^{- i \arccos(\frac{\sigma}{l}\cos\frac{2\pi m_b}{m_a})} 
        &=
        \frac{2(\sigma\cos\frac{2\pi m_b}{m_a})}{l} \\
        &=
        \frac{\sigma}{l}(\zeta_{m_a}^{m_b} + \zeta_{m_a}^{-m_b} ) \\
        &=
        \frac{\sigma}{l}\zeta_{m_a}^{m_b}(1 + \zeta_{m_a}^{-2m_b})
        \in \Omega.
    \end{align*}
    Taking the norm $N=N_{\mathbb{Q}(\zeta_{m_a})/\mathbb{Q}}$ from \(\mathbb{Q}(\zeta_{m_a})\) to \(\mathbb{Q}\), we obtain
\begin{align}
N\left(\frac{\sigma}{l} \zeta_{m_a}^{m_b}(1 + \zeta_{m_a}^{-2m_b}) \right)
&=
N\left(\frac{\sigma}{l}\right)
N\left(\zeta_{m_a}^{m_b}\right)
N\left(1+\zeta_{m_a}^{-2m_b}\right) \notag \\
&=
\left(-\frac{\sigma}{l}\right)^{\varphi(m_a)}
N\left(1+\zeta_{m_a}^{-2m_b}\right) \in \Omega, \label{Npro0}
\end{align}
where we used the multiplicativity of the norm \eqref{norm} and Lemma~\ref{keylemma}. We evaluate $N\left(1+\zeta_{m_a}^{-2m_b}\right)$ by distinguishing the cases according to the parity of $m_a$.

\medskip
\noindent
\textbf{Case 1.}  $m_a$ is even.

Let $N' = N'_{\mathbb{Q}(\zeta_{m_a/2})/\mathbb{Q}}$ denote the norm from \(\mathbb{Q}(\zeta_{m_a/2})\) to \(\mathbb{Q}\). Since 
\[\gcd(2m_b,m_a)=2,\] we have
\begin{align}
   N\left(1+\zeta_{m_a}^{-2m_b}\right)
   &= \notag
   N\left(1+\zeta_{\frac{m_a}{2}}^{-m_b}\right) \\
   &= \label{nn'0}
\left(N'\left(1+\zeta_{\frac{m_a}{2}}^{-m_b}\right) \right)^2 \\
&= \notag
\begin{cases}
p^2 & m_a=4p^k \text{ for some prime } p, \text{ and } k\ge1,\\
1 & \text{otherwise},
\end{cases}
\end{align}
where the second equality follows from Lemma~\ref{Chinese} and the third equality follows from Lemma~\ref{keylemma}.

\textbf{(1)} If $m_a \neq 4p^k$, then we obtain the following. 
\[
\frac{\sigma}{l} \in \Omega \cap \mathbb{Q} = \mathbb{Z},
\]
from \eqref{OQZ} and \eqref{Npro0}. 

\textbf{(2)} If \(m_a=4p^k\) with some prime \(p\) and \(k\ge1\), substituting the above identity into \eqref{Npro0}, we obtain
\[
p^2\left(-\frac{\sigma}{l}\right)^{\varphi(4p^k)} \in \Omega \cap \mathbb{Q} = \mathbb{Z}.
\]
Since \(\varphi(4p^k)>2\), it follows that
\[
\frac{\sigma}{l}\in\mathbb{Z}.
\]
From Parts~\textbf{(1)} and \textbf{(2)}, for every even $m_a$, we obtain
\begin{align*}
\frac{\sigma}{l} \in \mathbb{Z}.
\end{align*}

\medskip
\noindent
\textbf{Case 2.} $m_a$ is odd.

In this case, by Lemma~\ref{keylemma}, we have
\[
N(1+\zeta_{m_a}^{-2m_b})=1.
\]
Thus, from \eqref{Npro0}, we obtain
\[
\left(-\frac{\sigma}{l}\right)^{\varphi(m_a)}
\in \Omega\cap\mathbb{Q}=\mathbb{Z}.
\]
Since $\varphi(m_a)>0$, the above condition implies
\[
\frac{\sigma}{l}\in\mathbb{Z}.
\]
Therefore, combining Cases~\textbf{1} and \textbf{2}, we conclude that
\begin{align}\label{fsigmal}
\frac{\sigma}{l}\in\mathbb{Z}
\end{align}
for every $\sigma\in\Spec(M)$.
Since $G$ is a connected $l$-regular graph, $l$ is the largest eigenvalue of its adjacency matrix $M$ and all other eigenvalues $\sigma' \in \Spec(M) \setminus \{l\}$ satisfy $-l \leq \sigma' < l$.
Therefore, \eqref{fsigmal} is satisfied only by
\[
\sigma \in \{-l,0,l\}.
\]
Note that, according to the Perron-Frobenius theorem~\cite{BH}, the multiplicity of the largest eigenvalue $l$ is one. Thus, since
\[
\sum_{\sigma \in \Spec(M)}\sigma = 0,
\]
the multiplicity of $-l$ is also one, that is, $G$ is a regular bipartite graph $K_{l,l}$.

($\Leftarrow$): By Proposition~\ref{SMT2}, the spectrum of $U_\tau$ on a complete bipartite graph is explicitly given and periodicity follows immediately.

\end{proof}

As a consequence of Theorem~\ref{mainQ}, many graphs whose adjacency matrices have only rational eigenvalues do not admit periodic QGWs. In particular, \(K_2\) is the only complete graph that admits a periodic QGW. Hence, even the cycle graph \(C_3\), which is periodic for the Grover walk, does not admit a periodic QGW in the present QGW model.

\subsection{Periodicity of strongly regular graphs}

Next, we investigate the effect of 
$\tau$ on periodicity for strongly regular graphs.
According to \cite{YNIE}, if $\tau=0$, that is, in the case of Grover walks, the parameters of periodic SRGs are $(2l, l, 0, l)$, $(3\nu, 2\nu, \nu, 2\nu)$, and $(5, 2, 0, 1)$~\cite{YNIE}. 

\begin{thm}\label{thm SRG}
Let $G$ be a strongly regular graph $(n, l, \nu, \mu)$-SRG. For a dimensionless coupling constant $\tau =-l \tan\phi \neq0$,  where $\phi=\mathrm{Arg}(l - i\tau)\in 2\pi \mathbb{Q}$, set $U_{\tau}= U_{\tau}(G,\tau)$. Then $U_{\tau}$ is  periodic, if and only if 
$G$ is $(2l, l, 0, l)$-SRG, that is, $G$ is a regular bipartite graph $K_{l, l}$.

\end{thm}

\begin{proof}
($\Rightarrow$):
    By Lemma~\ref{SRG} and Lemma~\ref{regularT}, the eigenvalues of $T=T(G)$ are given as follows. 
    \[
    1, \frac{\sigma_+}{l}, \frac{\sigma_-}{l},
    \]
    where 
    \[
        \sigma_{\pm} 
    = \frac{\nu-\mu \pm \sqrt{(\nu-\mu)^2 + 4(l-\mu)}}{2}.
    \]
    Let $m_a$ and $m_b$ be coprime 
    integers such that
    \[
    \phi
    =2\pi\frac{m_b}{m_a}.
    \]
    Note that because of  $l\ge 1$ and $\tau\neq 0$, we have $m_a\neq 1, 2,4$.
  From Lemma~\ref{periodicity},
if $U_\tau$ is periodic, then  there exists $m\in\mathbb{N}$ that satisfies
\[
\left(
e^{
\pm i\arccos\left(
\frac{\sigma_+}{l}
\cos\frac{2\pi m_b}{m_a}
\right)}
\right)^m= 
\left(
e^{
\pm i\arccos\left(
\frac{\sigma_-}{l}
\cos\frac{2\pi m_b}{m_a}
\right)}
\right)^m=
1.
\]
    Therefore, letting $\Omega$ denote the set of algebraic integers, we have
    \[
    e^{\pm i \arccos(\frac{\sigma_+}{l}\cos\frac{2\pi m_b}{m_a})},  
    e^{\pm i \arccos(\frac{\sigma_-}{l}\cos\frac{2\pi m_b}{m_a})}
    \in \Omega.
    \]
    Since $\Omega$ is a ring, we have
    \begin{align}\label{splus}
        e^{ i \arccos(\frac{\sigma_+}{l}\cos\frac{2\pi m_b}{m_a})} 
        +
        e^{- i \arccos(\frac{\sigma_+}{l}\cos\frac{2\pi m_b}{m_a})} 
        =
        \frac{2(\sigma_+\cos\frac{2\pi m_b}{m_a})}{l} \in \Omega,
    \end{align}
    and we have
    \begin{align}\label{sminus}
     \frac{2(\sigma_-\cos\frac{2\pi m_b}{m_a})}{l} \in \Omega.
    \end{align}
    Taking the sum of \eqref{splus} and \eqref{sminus}, we obtain
    \begin{align*}
    \frac{2 (\sigma_+ + \sigma_-)\cos\frac{2\pi m_b}{m_a}}{l} 
    &=
    \frac{(\nu -\mu)}{l} (\zeta_{m_a}^{m_b} + \zeta_{m_a}^{-m_b}) \\
    &=
    \frac{(\nu -\mu)}{l} \zeta_{m_a}^{m_b}(1 + \zeta_{m_a}^{-2m_b}) \in \Omega,
    \end{align*}
    where the first equality  follows from \eqref{watoseki}. 
    Taking the norm $N=N_{\mathbb{Q}(\zeta_{m_a})/\mathbb{Q}}$ from \(\mathbb{Q}(\zeta_{m_a})\) to \(\mathbb{Q}\), we obtain
\begin{align}
N\left(\frac{(\nu -\mu)}{l} \zeta_{m_a}^{m_b}(1 + \zeta_{m_a}^{-2m_b}) \right)
&=
N\left(\frac{\nu-\mu}{l}\right)
N\left(\zeta_{m_a}^{m_b}\right)
N\left(1+\zeta_{m_a}^{-2m_b}\right) \notag \\
&=
\left(-\frac{\nu-\mu}{l}\right)^{\varphi(m_a)}
N\left(1+\zeta_{m_a}^{-2m_b}\right) \in \Omega, \label{Npro}
\end{align}
where we used the multiplicativity of the norm \eqref{norm} and Lemma~\ref{keylemma}.
We evaluate $N\left(1+\zeta_{m_a}^{-2m_b}\right)$ by distinguishing the cases according to the parity of $m_a$.

\medskip
\noindent
\textbf{Case 1.}  $m_a$ is even.

Let $N' = N'_{\mathbb{Q}(\zeta_{m_a/2})/\mathbb{Q}}$ denote the norm from \(\mathbb{Q}(\zeta_{m_a/2})\) to \(\mathbb{Q}\). Since 
\[\gcd(2m_b,m_a)=2,\] we have
\begin{align}
   N\left(1+\zeta_{m_a}^{-2m_b}\right)
   &=
   N\left(1+\zeta_{\frac{m_a}{2}}^{-m_b}\right) \notag\\
&=
\left(N'\left(1+\zeta_{\frac{m_a}{2}}^{-m_b}\right) \right)^2  \label{nn'}\\
&= \notag
\begin{cases}
p^2 & m_a=4p^k \text{ for some prime } p, \text{ and } k\ge1,\\
1 & \text{otherwise,}
\end{cases}
\end{align}
where the second equality follows from Lemma~\ref{Chinese} and where the third equality follows from Lemma~\ref{keylemma}.

\textbf{(i)} If $m_a \neq 4p^k$, then we obtain the following. 
\[
\frac{\nu-\mu}{l} \in \Omega \cap \mathbb{Q} = \mathbb{Z},
\]
from \eqref{OQZ} and \eqref{Npro}. Since $0 \leq \nu \leq l-2$, and
    $1 \leq \mu \leq l$, the above condition holds only if 
    \begin{align}\label{nml1}
        \nu - \mu \in \{ 0, -l\}.
    \end{align}
Taking the product of \eqref{splus} and \eqref{sminus}, we obtain
    \begin{align*}
    \frac{2(\sigma_+\cos\frac{2\pi m_b}{m_a})}{l} 
    \frac{2(\sigma_-\cos\frac{2\pi m_b}{m_a})}{l}
    &=
        \frac{\mu-l}{l^2}\zeta_{\frac{m_a}{2}}^{m_b}(1 + \zeta_{\frac{m_a}{2}}^{-m_b})^2 \in \Omega 
\end{align*}
from \eqref{watoseki}. Taking the norm $N=N_{\mathbb{Q}(\zeta_{m_a})/\mathbb{Q}}$ from \(\mathbb{Q}(\zeta_{m_a})\) to \(\mathbb{Q}\), and noting that \(m_a \neq 4p^k\), we obtain the following.
\begin{align}
N\left(\frac{\mu-l}{l^2}\zeta_{\frac{m_a}{2}}^{m_b}(1 + \zeta_{\frac{m_a}{2}}^{-m_b})^2 \right)
&=
N\left(\frac{\mu-l}{l^2}\right)
N\left(\zeta_{\frac{m_a}{2}}^{m_b}\right)
N\left(1+\zeta_{\frac{m_a}{2}}^{-m_b}\right)^2 \notag \\
&=
\left(\frac{\mu-l}{l^2}\right)^{\varphi(m_a)}
\left(N'\left(1+\zeta_{\frac{m_a}{2}}^{-m_b}\right) \right)^4 \notag
\\
&= \left(\frac{\mu-l}{l^2}\right)^{\varphi(m_a)}
\in \Omega \cap \mathbb{Q} =\mathbb{Z}, \notag
\end{align}
where we used equation~\eqref{nn'}, the multiplicativity of the norm \eqref{norm} and Lemma~\ref{keylemma}.
 Since $1 \leq \mu \leq l$, the above condition holds only if 
    \begin{align}\label{ml1}
        \mu = l. 
    \end{align}
    From \eqref{4para}, \eqref{nml1}, and \eqref{ml1}, we obtain
    \[
    (n, l, \nu, \mu) =(2l, l, 0, l).
    \]

\textbf{(ii)} If \(m_a=4p^k\) with some prime \(p\) and \(k\ge1\), substituting the above identity into \eqref{Npro}, we obtain
\[
p^2\left(-\frac{\nu-\mu}{l}\right)^{\varphi(4p^k)} \in \Omega \cap \mathbb{Q} = \mathbb{Z}.
\]
Since $p$ is a prime and \(\varphi(4p^k)>2\), it follows that
\[
\frac{\nu-\mu}{l}\in\mathbb{Z}.
\]
Because $0 \leq \nu \leq l-2$, and
    $1 \leq \mu \leq l$, the above condition holds only if 
    \begin{align}
        \nu - \mu \in \{0, -l\}. \label{2para1}
    \end{align}
Moreover, taking the product of \eqref{splus} and \eqref{sminus}, we obtain
    \begin{align*}
    \frac{2(\sigma_+\cos\frac{2\pi m_b}{m_a})}{l} 
    \frac{2(\sigma_-\cos\frac{2\pi m_b}{m_a})}{l}
    &=
        \frac{\mu-l}{l^2}\zeta_{\frac{m_a}{2}}^{m_b}(1 + \zeta_{\frac{m_a}{2}}^{-m_b})^2 \in \Omega 
\end{align*}
from \eqref{watoseki}. Taking the norm $N=N_{\mathbb{Q}(\zeta_{m_a})/\mathbb{Q}}$ from \(\mathbb{Q}(\zeta_{m_a})\) to \(\mathbb{Q}\), and noting that \(m_a=4p^k\), we obtain the following.
\begin{align}
N\left(\frac{\mu-l}{l^2}\zeta_{\frac{m_a}{2}}^{m_b}(1 + \zeta_{\frac{m_a}{2}}^{-m_b})^2 \right)
&=
N\left(\frac{\mu-l}{l^2}\right)
N\left(\zeta_{\frac{m_a}{2}}^{m_b}\right)
N\left(1+\zeta_{\frac{m_a}{2}}^{-m_b}\right)^2 \notag \\
&=
\left(\frac{\mu-l}{l^2}\right)^{\varphi(m_a)}
\left(N'\left(1+\zeta_{\frac{m_a}{2}}^{-m_b}\right) \right)^4 \notag
\\
&= p^4\left(\frac{\mu-l}{l^2}\right)^{\varphi(4p^k)}
\in \Omega \cap \mathbb{Q} =\mathbb{Z}, \label{Npro2}
\end{align}
where we used equation~\eqref{nn'}, the multiplicativity of the norm \eqref{norm} and Lemma~\ref{keylemma}. \textbf{(ii-a)} If $p=2$, from \eqref{Npro2} and  Lemma~\ref{vphi}, we have
\begin{align}\label{Z1}
2^4\left(\frac{\mu-l}{l^2}\right)^{2^{k+1}}= 
\left(\frac{2}{l}\right)^4
\left(\frac{1}{l}\right)^{2^{k+1}-4}
\left(\frac{\mu-l}{l}\right)^{2^{k+1}} \in \mathbb{Z}.
\end{align}
Since $1 \leq\mu \leq l$, $2 \leq l$, and $0\leq 2^{k+1}-4$, we have 
\[
\left|\left(\frac{2}{l}\right)^4
\left(\frac{1}{l}\right)^{2^{k+1}-4}
\left(\frac{\mu-l}{l}\right)^{2^{k+1}}\right|<1.
\]
Therefore, \eqref{Z1} is met only if \begin{align}\label{ml2}
\mu=l.
\end{align}
Thus, from \eqref{4para}, \eqref{2para1}, and \eqref{ml2}, we obtain
    \[
    (n, l, \nu, \mu) =(2l, l, 0, l).
    \] 
\textbf{(ii-b)} If $p$ is an odd prime, from \eqref{Npro2} and Lemma~\ref{vphi}, we have
\begin{align}\label{Z2}
p^4\left(\frac{\mu-l}{l^2}\right)^{2p^{k-1}(p-1)}= 
\left(\frac{p}{l}\right)^4
\left(\frac{\mu-l}{l}\right)^{4}
\left(\frac{\mu-l}{l^2}\right)^{2p^{k-1}(p-1)-4}
\in \mathbb{Z}.
\end{align}
Since $1 \leq\mu \leq l$,  $2 \leq l$, and $0\leq2p^{k-1}(p-1)-4$, we have 
\[
\left|
\left(\frac{\mu-l}{l}\right)^{4}
\left(\frac{\mu-l}{l^2}\right)^{2p^{k-1}(p-1)-4}
\right| <1.
\]
If $\mu\neq l$, then the integer in \eqref{Z2} is nonzero.
Consequently, its absolute value is at least $1$, which implies
$p>l$.

Now, suppose that $\mu\neq l$. 
Write
\[
\left(\frac{\mu-l}{l}\right)^{4}
\left(\frac{\mu-l}{l^2}\right)^{2p^{k-1}(p-1)-4}
=\frac{N_1}{N_2},
\]
where \(N_1,N_2\in\mathbb{Z}\) are relatively prime and $N_2 \geq 2$.
By \eqref{Z2}, $p^4N_1/N_2\in\mathbb{Z}$.
Since $\gcd(N_1,N_2)=1$, it follows that
\[
N_2\mid p^4.
\]
Since $N_2\mid p^4$ and $N_2\ge 2$, there exists
$j\in\{1,2,3,4\}$ such that $N_2=p^j$.
Hence, $p\mid N_2$.
Moreover,  we also have
\[
N_2\mid l^{4p^{k-1}(p-1)-4}.
\]
Consequently, $p\mid l$, which contradicts $p>l$.
Therefore, we conclude 
\begin{align}\label{ml3}
\mu=l.
\end{align}
Thus, from \eqref{4para}, \eqref{2para1}, and \eqref{ml3}, we obtain
    \[
    (n, l, \nu, \mu) =(2l, l, 0, l).
    \] 
Therefore, the desired conclusion follows in Case~\textbf{(ii)} from Parts~\textbf{(ii-a)} and \textbf{(ii-b)}. Combining Cases~\textbf{(i)} and \textbf{(ii)}, we conclude that the assertion holds in Case~$1$.

\medskip
\noindent
\textbf{Case 2.}  $m_a$ is odd.

Using Lemma~\ref{keylemma} for \eqref{Npro0}, we obtain \[
\left(-\frac{\nu-\mu}{l}\right)^{\varphi(m_a)} \in \Omega \cap \mathbb{Q} = \mathbb{Z}.
\]
 Since $0 \leq \nu \leq l-2$, and
    $1 \leq \mu \leq l$, the above condition holds only if 
    \begin{align}\label{2para12}
        \nu - \mu \in \{0, -l\}. 
    \end{align}
Taking the product of \eqref{splus} and \eqref{sminus}, we obtain
    \begin{align*}
    \frac{2(\sigma_+\cos\frac{2\pi m_b}{m_a})}{l} 
    \frac{2(\sigma_-\cos\frac{2\pi m_b}{m_a})}{l}
    &=
        \frac{\mu-l}{l^2}\zeta_{m_a}^{m_b}(1 + \zeta_{m_a}^{-m_b})^2 \in \Omega 
\end{align*}
from \eqref{watoseki}. Taking the norm $N=N_{\mathbb{Q}(\zeta_{m_a})/\mathbb{Q}}$ from \(\mathbb{Q}(\zeta_{m_a})\) to \(\mathbb{Q}\), we obtain the following.
\begin{align}
N\left(\frac{\mu-l}{l^2}\zeta_{m_a}^{m_b}(1 + \zeta_{m_a}^{-m_b})^2 \right)
&=
N\left(\frac{\mu-l}{l^2}\right)
N\left(\zeta_{m_a}^{m_b}\right)
N\left(1+\zeta_{m_a}^{-m_b}\right)^2 \notag \\
&= \left(\frac{\mu-l}{l^2}\right)^{\varphi(m_a)}
\in \Omega \cap \mathbb{Q} =\mathbb{Z}, \notag
\end{align}
where we used  the multiplicativity of the norm \eqref{norm} and Lemma~\ref{keylemma}.
 Since $1 \leq \mu \leq l$, the above condition holds only if 
    \begin{align}\label{ml12}
        \mu = l. 
    \end{align}
    From \eqref{4para}, \eqref{2para12}, and \eqref{ml12}, we obtain
    \[
    (n, l, \nu, \mu) =(2l, l, 0, l).
    \]
($\Leftarrow$): This is exactly Theorem~\ref{mainQ}. 
\end{proof}


\subsection{Periodicity of cycle graphs}

\begin{thm} \label{thm cycle}
    Let $G$ be a cycle graph $C_n$. For a dimensionless coupling constant $\tau =-l \tan\phi \neq0$,  where $\phi=\mathrm{Arg}(2 - i\tau)\in 2\pi \mathbb{Q}$, set $U_{\tau}= U_{\tau}(G,\tau)$. Then $U_{\tau}$ is  periodic, if and only if either $n=4$, or $n=8$ and $\tau=\pm 2$.
\end{thm}

\begin{proof}
($\Rightarrow$): 
     The eigenvalues of $T=T(G)$ are given below. 
   \[
    \Spec(T) = \left\{\cos \left(\frac{2\pi}{n}k\right) \mid k=0, 1, \dots, n-1\right\}.
    \]
Let $m_a$ and $m_b$ be coprime 
    integers such that
    \[
    \phi
    =2\pi\frac{m_b}{m_a}.
    \]
    Note that because of  $l\ge 1$ and $\tau\neq 0$, we have $m_a\neq 1, 2,4$.
  From Lemma~\ref{periodicity},
if $U_\tau$ is periodic, then  there exists $m\in\mathbb{N}$ that satisfies
\[
e^{\pm mi \arccos\left(\cos \left(\frac{2\pi}{n}k\right)\cos\frac{2\pi m_b}{m_a}\right)}=1
\]
for every $k = 0, 1, \dots,n-1.$
Therefore, letting $\Omega$ denote the set of algebraic integers, we have
    \[
    e^{\pm i \arccos\left(\cos \left(\frac{2\pi}{n}k\right)\cos\frac{2\pi m_b}{m_a}\right)}
    \in \Omega.
    \]
    Since $\Omega$ is a ring, we have
\begin{align}
&e^{ i \arccos\left(\cos \left(\frac{2\pi}{n}k\right)\cos\frac{2\pi m_b}{m_a}\right)} +
e^{- i \arccos\left(\cos \left(\frac{2\pi}{n}k\right)\cos\frac{2\pi m_b}{m_a}\right)} \notag \\
&=
2\cos \left(\frac{2\pi}{n}k\right)\cos\frac{2\pi m_b}{m_a}
    \in \Omega. \label{coscos}
\end{align}

We distinguish two cases according to whether $n$ has an odd factor.

\medskip
\noindent
\textbf{Case 1.}
Suppose that
\[
n=2^{r}(2n'+1),
\]
where $r\geq 0$ is an integer and $n'>0$ is an integer. Taking the sum of \eqref{coscos} over
\[
k=2^{r},\,2^{r}2,\,\ldots,\,2^{r}n',
\]
we obtain
\begin{align*}
2\cos\frac{2\pi m_b}{m_a}
\sum_{j=1}^{n'}
\cos\left(\frac{2\pi j}{2n'+1}\right) 
&=
-\cos\frac{2\pi m_b}{m_a} \\
&=
-\frac{1}{2}\zeta_{m_a}^{m_b}(1+\zeta_{m_a}^{-2m_b})
\in\Omega.
\end{align*}
Taking the norm 
from \(\mathbb{Q}(\zeta_{m_a})\) to \(\mathbb{Q}\), then from Lemma~{\ref{keylemma}} and \eqref{normr}, we obtain the following.
\begin{align*}
\frac{p}{2^{\varphi(m_a)}} \in \Omega \cap \mathbb{Q}=\mathbb{Z},
\end{align*}
where $p$ is $1$ or a prime number. Since $\varphi(m_a) >1$, there is no $m_a$ that satisfies the above condition.

\medskip
\noindent
\textbf{Case 2.}
Suppose that
\[
n=2^{r'},
\]
where $r'\geq 2$ is an integer. If $r'=2$, then $G=K_{2,2}$, which is periodic by Theorem~\ref{thm SRG}. Hence, we may assume that $r'\geq 3$.
Taking $k=2^{r'-3}$
in \eqref{coscos}, we obtain
\begin{align*}
    \sqrt{2}\cos\frac{2\pi m_b}{m_a} \in \Omega.
\end{align*}
Thus, we have
\begin{align}
2\cos^2\frac{2\pi m_b}{m_a}
=
\frac{1}{2}\zeta_{\frac{m_a}{\gcd(m_a,2)}}^{\frac{2m_b}{\gcd(m_a,2)}}\left(1+ \zeta_{\frac{m_a}{\gcd(m_a,2)}}^{-\frac{2m_b}{\gcd(m_a,2)}}\right)^2
    \in \Omega.\label{bbbbbb}
\end{align}
Let $N=N_{\mathbb{Q}(\zeta_{{m_a}/{\gcd(m_a,2)}})/\mathbb{Q}}$ be the norm from \(\mathbb{Q}(\zeta_{{m_a}/{\gcd(m_a,2)}})\) to \(\mathbb{Q}\).
Then, taking the norm $N$ of \eqref{bbbbbb}, we obtain the following.
\begin{align*}
    & \frac{1}{N(2)}N(\zeta_{\frac{m_a}{\gcd(m_a,2)}}^{m_b})^{\frac{2}{\gcd(m_a,2)}}N\left(1+ \zeta_{\frac{m_a}{\gcd(m_a,2)}}^{-\frac{2m_b}{\gcd(m_a,2)}}\right)^2 \\
    =&\frac{(-1)^{\varphi\left(\frac{m_a}{\gcd(m_a,2)}\right)\frac{2}{\gcd(m_a,2)}}p'^2}{2^{\varphi\left(\frac{m_a}{\gcd(m_a,2)}\right)}} \in \Omega\cap \mathbb{Q}=\mathbb{Z},
\end{align*}
where $p'$ is $1$ or a prime number from Lemma~{\ref{keylemma}}. $\varphi\left({m_a}/{\gcd(m_a,2)}\right)$ is even due to $m_a \neq 2, 4$. Hence,  this condition is satisfied only when $p'=2$ and ${{\varphi\left({m_a}/{\gcd(m_a,2)}\right)}}=2$, that is, by Lemma~\ref{keylemma} when $m_a=2^3$. Thus, \[\tau =-2 \tan\frac{2\pi m_b}{m_a} =\pm 2.\]
Moreover, taking $k=1$ 
in \eqref{coscos}, we obtain
\begin{align*}
\sqrt{2}\cos\frac{2\pi }{n} \in \Omega.
\end{align*}
Thus, 
\begin{align*}
    2\cos^2 \frac{2\pi}{n}
    &=
    \frac{1}{2}\zeta_{\frac{n}{2}}\left(1+\zeta_{\frac{n}{2}}^{-1}\right)^2 \in \Omega.
\end{align*}
Taking the norm from $\mathbb{Q}(\zeta_{n/2})$ to
$\mathbb{Q}$, we obtain
\[
\frac{p'^2}{2^{\varphi(n/2)}}\in\Omega\cap\mathbb{Q}=\mathbb{Z},
\]
where $p'$ is $1$ or a prime number.
Since $n/2$ is a power of $2$ greater than or equal to $4$,
we conclude that $p'=2$ and $\varphi(n/2)=2$.
Hence, $n=8$.

($\Leftarrow$): 
This follows immediately by verifying that the eigenvalues of $U_\tau$
satisfy the condition in Lemma~\ref{periodicity}.

\end{proof}


\section*{Acknowledgements}
E.S. acknowledges financial support from the Grant-in-Aid of Scientific Research (C) JSPS KAKENHI Grant No.~24K06863. 

\section*{Data availability}
No datasets were generated or analyzed during the current study.
\appendix

\section{Preliminary Results}

\subsection{Proof of Lemma~\ref{keylemma}}

\begin{proof}
    We first show that
\[
N(\zeta_n)=(-1)^{\varphi(n)}
\]
    for every \(n\geq 2\).  Let $\Phi_n(x)$ be the $n$-th cyclotomic polynomial.  By the definition of the norm and the cyclotomic polynomial, we have
\[
N(\zeta_n)=(-1)^{\varphi(n)}\Phi_n(0).
\]
Then, from Lemma~\ref{Phi} we obtain
\[
N(\zeta_n)=(-1)^{\varphi(n)}.
\]

Next, we prove 
\[
N(1+\zeta_n)=
\begin{cases}
p & n=2p^k \text{ for some prime } p, \text{ and } k\ge1,\\
1 & \text{otherwise}
\end{cases}
\]
for every $n \geq 3$.
By the definition of the norm and the cyclotomic polynomial, we have
\begin{align}
N(1+\zeta_n)&= (-1)^{\varphi(n)}\Phi_n(-1) \notag\\
&=\Phi_n(-1), \label{N+}
\end{align}
where the second equality follows from $\varphi(n)\equiv 0 \pmod 2$ for $n \geq 3.$
We evaluate \(\Phi_n(-1)\) by distinguishing the cases according to the parity of $n$.

\medskip
\noindent
\textbf{Case 1.}  \(n\) is odd.

The roots of \(\Phi_n(-x)\) are
\[
-\zeta_n^j
=
e^{2\pi i\frac{n+2j}{2n}},
\qquad (j,n)=1.
\]
Since \(n\) is odd and \(\gcd(n,j)=1\), we have
\[
\gcd(n,n+2j)=\gcd(n,2j)=1.
\]
Moreover, \(n+2j\) is odd, and hence
\[
\gcd(n+2j,2n)=1.
\]
Therefore, \(-\zeta_n^j\) is the primitive root \(2n\) of unity, and thus is a root of \(\Phi_{2n}(x)\). Since \(\Phi_n(-x)\) and \(\Phi_{2n}(x)\) have the same roots and both polynomials are monic with the same degree,
\[
\varphi(2n)=\varphi(n),
\]
we obtain
\begin{align}\label{oddPhi}
\Phi_{2n}(x)=\Phi_n(-x).
\end{align}
By substituting \(x=1\), we get
\begin{align*}
\Phi_{n}(-1)&=\Phi_{2n}(1)
=
1,
\end{align*}
where the second equality follows from Lemma~\ref{Phi}, since \(2n\) is not a prime power.
Substituting this into \eqref{N+}, we obtain
\[
N(1+\zeta_n)=1.
\]

\medskip
\noindent
\textbf{Case 2.}  \(n\) is even.

\noindent
Let $n=2m$ for some integer \(m\geq2\). We first consider the case where \(m\) is odd. Then, we have 
\[
\Phi_{2m}(x) = \Phi_m(-x)
\]
from \eqref{oddPhi}. By substituting $x=-1$, we get 
\begin{align*}
\Phi_{2m}(-1) &= \Phi_m(1) \\
&=
\begin{cases}
p & m=p^k \text{ for some odd prime } p \text{ and } k\ge1,\\
1 & \text{otherwise},
\end{cases}
\end{align*}
where the second equality follows from Lemma~\ref{Phi}. Substituting this into \eqref{N+}, we obtain
\[
N(1+\zeta_n)=\begin{cases}
p & n=2p^k \text{ for some odd prime } p \text{ and } k\ge1,\\
1 & \text{otherwise}.
\end{cases}
\]
We next consider the case where \(m\) is even, that is, $n= 2m =4l$ for some integer $l \geq 1.$ The roots of \(\Phi_n(-x)\) are
\[
-\zeta_n^j
=
e^{2\pi i\frac{2l+j}{4l}},
\qquad (j,n)=1.
\]
Since \(\gcd(j,n)=\gcd(j,4l)=1\) , \(j\) is odd. Hence, \(2l+j\) is odd. Therefore,
\begin{align*}
\gcd(2l+j,4l)
&=\gcd(2l+j,l) \\
&=\gcd(j,l) \\
&=1.
\end{align*}
Thus, \(-\zeta_n^j\) is also a primitive \(n\)-th root of unity, and it is a root of \(\Phi_{n}(x)\). Since \(\Phi_n(-x)\) and \(\Phi_n(x)\) have the same roots and both polynomials are monic with the same degree,
we obtain
\begin{align*}
\Phi_{n}(x)=\Phi_n(-x).
\end{align*}
By substituting \(x=1\), we get
\begin{align*}
\Phi_{n}(-1)&=\Phi_{4l}(1) \\
&=
\begin{cases}
2 & l=2^k  \text{ and } k\ge 0,\\
1 & \text{otherwise},
\end{cases}
\end{align*}
where the second equality follows from Lemma~\ref{Phi}.
Substituting this into \eqref{N+}, we obtain
\[
N(1+\zeta_n)=
\begin{cases}
2 & n=2^k  \text{ and } k\ge2,\\
1 & \text{otherwise}.
\end{cases}
\]

\end{proof}

\subsection{Proof of Lemma~\ref{Chinese}}

\begin{proof}
By Definition~\ref{defi norm},
\[
N\!\left(q(\zeta_{m_1})\right)
=
\prod_{r\in(\mathbb Z/m_1m_2\mathbb Z)^\times}
q(\zeta_{m_1}^r).
\]

By the Chinese remainder theorem,
\[
(\mathbb Z/m_1m_2\mathbb Z)^\times
\cong
(\mathbb Z/m_1\mathbb Z)^\times
\times
(\mathbb Z/m_2\mathbb Z)^\times.
\]
Hence, every residue class
$r = r_{(a,b)}\in(\mathbb Z/m_1m_2\mathbb Z)^\times$
is uniquely determined by a pair
\[
(a,b)
\in
(\mathbb Z/m_1\mathbb Z)^\times
\times
(\mathbb Z/m_2\mathbb Z)^\times,
\]
where
\[
r_{(a,b)}\equiv a\pmod{m_1},
\qquad
r_{(a,b)}\equiv b\pmod{m_2}.
\]
For each fixed
$a\in(\mathbb Z/m_1\mathbb Z)^\times$, there are exactly
$\varphi(m_2)$
choices of
$b\in(\mathbb Z/m_2\mathbb Z)^\times$. 
Thus, each factor
$q(\zeta_{m_1}^r) = q(\zeta_{m_1}^a)$
appears exactly
$\varphi(m_2)$
times. 
Therefore,
\[
N\!\left(q(\zeta_{m_1})\right)
=
\prod_{a\in(\mathbb Z/m_1\mathbb Z)^\times}
q(\zeta_{m_1}^a)^{\varphi(m_2)}= N'\!\left(q(\zeta_{m_1})\right)^{\varphi(m_2)}.
\]
\end{proof}

\section{Proof of the Spectral Mapping Theorem}
    We derive the corresponding spectral mapping theorem for quantum graph walks associated with a regular graph. Let $G$ be a graph. We note that the boundary matrix $K = K(G) \in \mathbb{C}^{V \times \mathcal{A}}$ is defined by
\[
(K)_{x,e} = \begin{cases}\frac{1}{\sqrt{\deg x}} & x=t(e), \\
0 & \text{otherwise}.
\end{cases}
\]

We first present several lemmas that will be used to derive the spectral mapping theorem for quantum graph walks. Let $B \in \mathbb{C}^{\mathcal{A}(G) \times 2|V(G)|}$ be the matrix defined by 
\[
B=[K^* \, SK^*].
\]
Moreover, let $\mathcal{L} = \operatorname{Im}B$, and let its orthogonal complement be $\mathcal{L}^{\perp}$.

\begin{lem}[\cite{YNIE}] 
\label{perp}
    The following holds for the orthogonal complement $\mathcal{L}^{\perp}$ of $\mathcal{L}$.
    \[
    \mathcal{L}^{\perp}
    =\ker K \cap  \ker KS. 
    \]
\end{lem}
Combining Lemma~\ref{perp} with the fact that $S^2=I$, we obtain
\[
\mathcal{L}^{\perp}
=
(\ker K\cap\ker(I-S))
\oplus
(\ker K\cap\ker(I+S)).
\]
As the following lemma shows, the dimension of $\mathcal L^\perp$
depends on the structure of the underlying graph.
\begin{lem}[\cite{SMT}] \label{GSMT}
Let  $G=(V, E)$ be a graph. Define $\mathcal{C}_{\pm} := \ker K \cap \ker\left(
S \pm I
\right)$. Then, the following holds.
\[
\begin{cases}
    \dim \mathcal{C}_+ 
    =
    |E| - |V| +1, \\
    \dim \mathcal{C}_- 
    =
    |E| - |V| + \dim \Ker (T + I).
\end{cases}
\]
Especially,
\begin{enumerate}
    \item $G$ is a tree if and only if $\dim \mathcal{C}_\pm =0$.
    \item $G$ is an odd unicyclic graph if and only if $\dim \mathcal{C}_- =0$, $\dim \mathcal{C}_+ \neq0$. 
    \item $G$ satisfies neither $\rm(1)$ nor $\rm(2)$ if and only if
$\dim\mathcal C_\pm\neq0$.
\end{enumerate}

\end{lem}
In order to study the eigenvalues of $U_\tau$, we introduce the following matrix.
Let $\phi \in \mathbb{R}$ satisfy $e^{2i\phi}\neq \pm1 $.
We define
\[
\tilde{T} =
\begin{bmatrix}
    O & - I \\
    e^{2i\phi} I & (1 + e^{2i\phi}) T
\end{bmatrix}.
\]

\begin{lem}\label{kerM}
Under the above assumptions, the following holds. 
    \[
    \ker B 
    =
    \ker(\tilde{T}^2 - I)
    =
    \ker(\tilde{T}_0^2 - I), 
    \]
    where 
    \[
    \tilde{T}_0 = \begin{bmatrix}
        O & -I \\
        I & 2T
    \end{bmatrix}.
    \]
\end{lem}
\begin{proof}
    We first show that \[\ker(\tilde{T}^2 - I) = \ker(\tilde{T}_0^2 - I).\]
  Let
\[
\mathbf{f} =
\begin{bmatrix}
f_1 \\
f_2
\end{bmatrix},
\quad
f_1,f_2 \in \mathbb{C}^{V}.
\]
Suppose that $\mathbf{f} \in \ker(\tilde{T}_0^2-I)$. Then

\begin{align}
    \mathbf{f} \in \ker(\tilde{T}_0^2-1) 
    &\iff \begin{cases}
        f_1=-Tf_2 \\
        Tf_1 = f_2 - 2T^2f_2
    \end{cases} \notag \\
    &\iff \begin{cases}
        f_1=-Tf_2 \\
        (T^2-1)f_2 = 0. 
    \end{cases} \label{k}
\end{align}
By a similar calculation, we obtain from \eqref{k} that 
\begin{align*}
    \tilde{T}^2 \mathbf{f} = \mathbf{f}.
\end{align*}
The converse follows in a similar way. We next show that 
\[ \ker B = \ker(B^*B). \]
Inclusion $\ker B \subset \ker(B^*B)$ is immediate.
Conversely, if $f \in \ker(B^*B)$, then 
\begin{align*}
    B^*Bf=0 
    &\iff \begin{bmatrix}
        KBf \\
        KSBf
    \end{bmatrix} =0 \\
    &\iff Bf \in \ker K \, \cap \, \ker KS  \\
    &\iff Bf \in \mathcal{L}^{\perp}
\end{align*}
from lemma~\ref{perp}. By the definition of $\mathcal{L}$, we have $Bf \in \mathcal{L}$. Hence $Bf = 0$. 
Finally, we show that 
\[ \ker B^*B =\ker(\tilde{T}_0^2 - I).\]
Let
\[
W := \begin{bmatrix}
    -\frac{1}{2}I &O \\
    -T &-\frac{1}{2}I
\end{bmatrix}.
\]
Then
\[
W^{-1} = \begin{bmatrix}
    -2I &O \\
    4T &-2I
\end{bmatrix} ,
\]
and
\[
W(\tilde{T}_0^2-1) = \begin{bmatrix}
    I&T\\
    T&I
\end{bmatrix} .
\]
Suppose that $\mathbf{f} \in \ker B^*B$. Then
\begin{align*}
    g \in \ker B^*B 
    &\iff
    B^*Bg =0 \\
    &\iff
    \begin{bmatrix}
        I&T \\
        T&I
    \end{bmatrix}g =0\\
    &\iff
    W(\tilde{T}_0^2-1)g =0\\
    &\iff
    (\tilde{T}_0^2-1)g =0 \\
    &\iff 
    g \in \ker(\tilde{T}_0^2 - I).
\end{align*}
\end{proof}

\begin{lem}\label{M1M2}
    Let $M_1, M_2 \in \mathbb{C}^{n \times n}$ for $n \in \mathbb{N}$. Then the following holds.
    \[
    \dim \ker (M_1M_2) \leq \dim \ker M_1 + \dim \ker M_2.
    \]
\end{lem}

\begin{proof}
Define the restriction
\[
\begin{aligned}
f:\ker(M_1M_2)&\longrightarrow \ker M_1,\\
x&\longmapsto M_2x .
\end{aligned}
\]
Since
\[
M_1(M_2x)=0
\qquad
(x\in\ker(M_1M_2)),
\]
this map is well defined.
By the rank-nullity theorem,
\[
\dim\ker(M_1M_2)
=
\dim\ker(f)
+
\operatorname{rank}(f).
\]
Since
\[
\operatorname{Im}
(f)
\subseteq \ker M_1,
\]
we obtain
\[
\operatorname{rank}(f)
\le
\dim\ker M_1.
\]
Moreover,
\[
\ker (f)
=
\ker(M_1M_2)\cap\ker M_2
=
\ker M_2,
\]
where the last equality follows from
\[
\ker M_2\subseteq\ker(M_1M_2).
\]
Hence,
\[
\dim\ker(M_1M_2)
\le
\dim\ker M_2+\dim\ker M_1.
\]
\end{proof}

   

\begin{lem}\label{Mphi}
    Let $\sigma \in \Spec (\tilde{T})$. Then we have 
    \begin{align*}
       \Big \{ B\phi \mid \phi \in \ker\Big((\tilde{T}^2-I)(\tilde{T}-\sigma I)\Big) \Big\} 
        =
        \begin{cases}
            \{ B\phi \mid \phi \in \ker(\tilde{T}-\sigma I) \}&
             \sigma \neq \pm 1, \\
             \Big\{ B\phi \mid \phi \in \ker\Big((\tilde{T}-I)^2\Big) \Big\}
             &
             \sigma = 1, \\
             \Big\{B\phi \mid \phi \in \ker\left((\tilde{T}+I)^2\right)\Big\}   &
             \sigma = -1. 
        \end{cases}
    \end{align*}
\end{lem}
\begin{proof}
In the case where $\sigma \neq \pm 1$, since $(\tilde{T}-\sigma I)$, $(\tilde{T} \pm I)$
commute with each other, we have 
\[
\ker (\tilde{T}-I)+\ker(\tilde{T}+I)+\ker(\tilde{T}-\sigma I)
\subset
\ker\left((\tilde{T}^2-I)(\tilde{T}-\sigma I)\right).
\]
Hence, we obtain
\[
\dim\left(\ker (\tilde{T}-I)+\ker(\tilde{T}+I)+\ker(\tilde{T}-\sigma I)\right)
\leq
\dim\ker\left((\tilde{T}^2-I)(\tilde{T}-\sigma I)\right)
\]
Therefore, from Lemma~\ref{M1M2},
\[
\ker (\tilde{T}-I)+\ker(\tilde{T}+I)+\ker(\tilde{T}-\sigma I)
=
\ker\left((\tilde{T}^2-I)(\tilde{T}-\sigma I)\right),
\]
that is, 
\begin{align*}
 &\left\{ B\phi \mid \phi \in \ker\left((\tilde{T}^2-I)(\tilde{T}-\sigma I)\right) \right\} \\
        =&
           \{B(\phi_\sigma +\phi_- +\phi_+) \mid \phi_\sigma \in \ker(\tilde{T}-\sigma I), 
            \phi_- \in \ker(\tilde{T}- I), 
            \phi_+ \in \ker(\tilde{T}+ I) \}.
\end{align*}
By Lemma~\ref{kerM},
\[
\ker (\tilde{T} \pm I) \subset \ker (\tilde{T}^2-I) = \ker B,
\]
we have
\[
B\phi_\pm = 0.
\]
We obtain the desired result. In the case where $\sigma = \pm 1$,  noting that $(\tilde{T}\pm  I)$, $(\tilde{T} \mp I)^2$
commute with each other, we obtain the desired result using the same argument.
\end{proof}

\begin{lem} \label{kerlambda}
    Let $\sigma \in \Spec(\tilde{T})$. Then we have 
    \[
    \ker (\tilde{T}-\sigma I) 
    = 
    \Big\{
    \begin{bmatrix}
        f \\
        -\sigma f
    \end{bmatrix} \mid f \in \ker \Big(T-\frac{e^{2i\phi}\sigma^{-1}+\sigma}{1+e^{2i\phi}} I\Big) 
    \Big\}.
    \]
\end{lem}
\begin{proof}
We prove the equivalence.

($\subset$): 
For $f, g \in \mathbb{C}^V$, let \[\mathbf{f}= \begin{bmatrix}
    f \\
    g
\end{bmatrix} \in \ker (\tilde{T}-\sigma I).\]
Then 
\begin{align*}
&(\tilde{T}-\sigma I)\mathbf{f}=\begin{bmatrix}
    -\sigma f -g \\
    e^{2i\phi}f+(1 + e^{2i\phi}) Tg-\sigma g 
\end{bmatrix}
=\begin{bmatrix}
        0 \\
        0
    \end{bmatrix}. \\
    \Longleftrightarrow 
    & 
    \begin{cases}
        g= -\sigma f , \\
        (e^{2i\phi}+\sigma^2)f-(1+e^{2i\phi})\sigma Tf =0.
    \end{cases}
\end{align*}
Since $(1+e^{2i\phi})\sigma \neq 0$, 
\[
Tf=\frac{e^{2i\phi}\sigma^{-1}+\sigma}{1+e^{2i\phi}}f.
\]
Therefore, 
\[
f \in \ker \Big(T-\frac{e^{2i\phi}\sigma^{-1}+\sigma}{1+e^{2i\phi}}I\Big).
\]

($\supset$): This follows by a straightforward computation and is omitted.

\end{proof}

Note that for $\sigma_T \in \Spec(T)$ and $\sigma \in \Spec(\tilde{T})$ the following relation holds between $\sigma_T$ and $\sigma$:
\[
\sigma_T=\frac{e^{2i\phi}\sigma^{-1}+\sigma}{1+e^{2i\phi}} .
\]
Therefore, solving this equation for $\sigma$, we obtain 
\begin{align}\label{lambda_T}
\sigma= e^{i\{-\phi\pm \arccos{(\sigma_T\cos{\phi})} \}}.
\end{align}

\begin{lem}\label{ker1}
     Under the assumption above that $e^{2i\phi} \neq \pm 1$, the following is holds.  
     \[
    \ker \Big((\tilde{T} \pm  I)^2 \Big)
    =  
    \ker (\tilde{T} \pm I).
    \]
\end{lem}

\begin{proof}
($\subset$):  
For $f, g \in \mathbb{C}^V$, let \[\mathbf{f}= \begin{bmatrix}
    f \\
    g
\end{bmatrix} \in \ker \Big((\tilde{T}\pm  I)^2\Big).\]
By applying elementary transformations to $(\tilde{T}\pm I)^2$, we can rewrite it as
\begin{align*}
    &(\tilde{T}\pm I)^2 \\
    &= \begin{bmatrix}
        (1-e^{2i\phi})I & -(1+e^{2i\phi})T \mp 2I \\
        e^{2i\phi}(1+e^{2i\phi})T \pm 2e^{2i\phi}I & (1-e^{2i\phi})I
        \pm
        2(1+e^{2i\phi})T
        +
        (1+e^{2i\phi})^2T^2
    \end{bmatrix}\\
    &\rightarrow
    \begin{bmatrix}
        (1-e^{2i\phi})I & -(1+e^{2i\phi})T \mp 2I \\
        (1+e^{2i\phi})T \pm 2e^{2i\phi}I & (1-e^{2i\phi})I
    \end{bmatrix}.
\end{align*}
 Solving $(\tilde{T}\pm I)^2 \mathbf{f} =0$ yields 
\begin{align}\label{fg}
&\begin{cases}
    f=\frac{(1+e^{2i\phi})T \pm 2I}{1-e^{2i\phi}}g, \\
    g=-\frac{(1+e^{2i\phi})T \pm 2e^{2i\phi}}{1-e^{2i\phi}}f.
\end{cases} \\
\Longleftrightarrow&
\begin{cases}
    (T^2 \pm 2T +I)f =0 \\
    (T^2 \pm 2T +I)g =0
\end{cases} \notag \\
\Longleftrightarrow&
\begin{cases}
    (T\pm I)^2f =0 \\
    (T\pm I)^2g =0
\end{cases} \notag
\end{align}
Therefore,
\[f,g \in \ker \big((T \pm I )^2\big).\]
Since 
$T$ is a real symmetric matrix, it is diagonalizable with an orthonormal basis of eigenvectors. Hence, all generalized eigenspaces of $T$ coincide with the corresponding eigenspaces, that is,
\[
f,g \in \ker (T\pm I).
\]
  At this point, we write $\mathbf{f}$ as 
  \[\mathbf{f} = \begin{bmatrix}
    f \\
    \pm f
\end{bmatrix} 
+
\begin{bmatrix}
    0 \\
    g \mp f
\end{bmatrix}.
\]
 By Lemma~\ref{kerlambda}, we have \[
\Big\{
    \begin{bmatrix}
        f \\
        \pm f
    \end{bmatrix} \mid f \in \ker (T\pm I) 
    \Big\} = \ker (\tilde{T}\pm I).
\]  
Moreover, from \eqref{fg}, we have
\begin{align*}
(g\mp f) &= \pm \frac{1+e^{2i\phi}}{1-e^{2i\phi}}(T\pm I)g =0,
\end{align*}
where the second equality follows from $g \in \ker (T\pm I)$.

($\supset$): The reverse inclusion is immediate.
\end{proof}

\begin{lem}\label{dimker}
     Let $\sigma \in \Spec(\tilde{T}),$ and let $\sigma_T \in \Spec(T)$. If $\sigma \neq \pm 1$, then we have 
    \[
    \dim \ker (T-\sigma_T I) 
    = 
    \dim \Big\{
    B\begin{bmatrix}
        f \\
        -\sigma f
    \end{bmatrix} \mid f \in \ker (T-\sigma_T I), \sigma_T=\frac{e^{2i\phi}\sigma^{-1}+\sigma}{e^{2i\phi}+1} 
    \Big\}.
    \] 
\end{lem}

\begin{proof}
    To prove that the two vector spaces have the same dimension, we define a linear map and show that it is an isomorphism. For $f \in \ker (T - \sigma_T I)$, set
\[
\mathbf{f} =
\begin{bmatrix}
f \\
- \sigma f
\end{bmatrix}.
\]   Define 
    \[
    \beta : \Big\{
    \mathbf{f} \mid f \in \ker (T-\sigma_T I) 
    \Big\} \to \Big\{
    B\mathbf{f} \mid f \in \ker (T-\sigma_T I) 
    \Big\}
    \]
    by $\beta(\mathbf{f})=B\mathbf{f}$. It is clear from the definition that this map is surjective. It remains to show that this map is injective. Let $\mathbf{f}\in \ker \beta$. Since $\beta(\mathbf{f})=B\mathbf{f}=0$, then $\mathbf{f}\in \ker B.$ Moreover, by Lemma~\ref{kerM} \[\mathbf{f}\in\ker B = \ker (\tilde{T}_0^2-I),\] where 
    \[
    \tilde{T}_0 = \begin{bmatrix}
        O & -I \\
        I & 2T
    \end{bmatrix}.
    \]
     Hence, note that 
     \[
     f \in \ker (T - \sigma_T I) =\ker \left(T - \frac{e^{2i\phi}\sigma^{-1}+\sigma}{e^{2i\phi}+1} I\right),
     \]
     we obtain
    \begin{align*}
        &(\tilde{T}_0^2-I)\mathbf{f}=0 \\
        \Longleftrightarrow &
        \begin{bmatrix}
            -2I & -2T \\
            2T & -2I+4T^2
        \end{bmatrix}
        \begin{bmatrix}
            f \\
            -\sigma f
        \end{bmatrix}
        =0 \\
        \Longleftrightarrow &
        \begin{cases} \dfrac{2(\sigma^2-1)}{e^{2i\phi}+1}f=0,\\\dfrac{2(\sigma^2-1)(e^{4i\phi}-e^{2i\phi}-2\sigma^2)} {\sigma(e^{2i\phi}+1)^2}f=0. \end{cases}
    \end{align*}   
Since $\sigma \neq 1$ by assumption, we have 
\[
f=0
\]
which implies that $\beta$ is injective. Thus, $\beta$ is an isomorphism. By the rank-nullity theorem, we have 
\begin{align}\label{rnt}
\dim \Big\{
    \mathbf{f} \mid f \in \ker (T-\sigma_T I) 
    \Big\} 
=\dim \ker \beta + \dim \operatorname{Im}\beta.
\end{align}
Here, note that
\[
\mathbf{f} =
\begin{bmatrix}
f \\
- \sigma f
\end{bmatrix},
\]
then the left hand side of \eqref{rnt} satisfies 
\[
\dim \Big\{
    \mathbf{f} \mid f \in \ker (T-\sigma_T I) 
    \Big\} 
=
\dim \ker (T-\sigma_T I). 
\]
On the other hand, from
\[
\dim \ker \beta=0,
\]
the right hand side of \eqref{rnt} satisfies
\[
\dim \ker \beta + \dim \operatorname{Im}\beta
=
\dim \Big\{
    B\mathbf{f} \mid f \in \ker (T-\sigma_T I) 
    \Big\}.
\]
Therefore, the assertion of the lemma holds.

    
\end{proof}

By the lemmas established above, we derive the following spectral mapping theorem for quantum graph walks. 
\begin{pro}
    Let $G$ be an $l$-regular graph, and let $\tau \neq 0$ be a dimensionless coupling constant. Set $\phi = \phi(G,\tau)=\mathrm{Arg}(l-i\tau)$. The multiset of eigenvalues of the time evolution matrix $U_{\tau}
    =U_{\tau}(G,\tau)$ is expressed as follows. 

\[
\begin{aligned}
\operatorname{Spec}(U_\tau|_{\mathcal L})
={}&
\left\{
e^{i\{-\phi\pm\arccos(\sigma_T\cos\phi)\}}
\mid
\sigma_T\in\operatorname{Spec}(T),\
\sigma_T\neq\pm1
\right\}\\
&\cup
\{e^{-2i\phi}\mid1\in\operatorname{Spec}(T)\}\\
&\cup
\{-e^{-2i\phi}\mid-1\in\operatorname{Spec}(T)\},
\end{aligned}
\]

\[
\Spec(U_\tau|_{\mathcal{L}^{\perp}})=
\begin{cases}
    \left\{1 \right\} & \text{$G$ is an odd unicyclic graph,}\\
    \emptyset  & \text{$G$ is a tree,} \\
    \left\{\pm1 \right\} & \text{otherwise.}
\end{cases}
\]
Moreover, 
\[
\ker (U_\tau|_{\mathcal{L}} - \sigma I)
=
\left\{
B\begin{bmatrix}
        f \\
        -\sigma f
    \end{bmatrix} 
\mid
f \in \ker (T - \sigma_T I)
\right\},
\]

\[
\ker (U_\tau|_{\mathcal{L}^{\perp}} \mp I)
=
\mathcal{C}_{\pm},
\]
where
\[
\mathcal{C}_{\pm} = \ker K \cap \ker\left(
S \pm I
\right),
\]
with 
\[
\begin{cases}
    \dim \mathcal{C}_+ 
    =
    |E| - |V| +1, \\
    \dim \mathcal{C}_- 
    =
    |E| - |V| + \dim \Ker (T + I).
\end{cases}
\]
\end{pro}

\begin{proof}
    We examine the product $U_\tau K^*$.
\begin{align}
    U_\tau K^* 
    &=
    SC_\tau K^* \notag\\
    &=
    S\left(\frac{2l}{l+i\tau}K^*K-I\right)K^* \notag\\
    &=
    \frac{2l}{l+i\tau}SK^*-SK^* \notag\\
    &=
    \frac{l-i\tau}{l+i\tau}SK^* \notag\\
    &=
    e^{2i\phi}SK^*,
    \label{UK}
\end{align}
where the second equality follows from \eqref{coin} and the third equality follows from $KK^*=I.$
Moreover, we examine the product $U_{\tau}SK^*$.
    \begin{align}
    U_\tau SK^* 
    &=
    SC_\tau SK^* \notag\\
    &=
    S\left(\frac{2l}{l+i\tau}K^*K-I\right)SK^* \notag\\
    &=
    \frac{2l}{l+i\tau}SK^*T-SK^* \notag\\
    &=
    (e^{2i\phi}+1)SK^*T-SK^*,
    \label{USK}
\end{align}
    where the third equality follows from $KSK^*=T$ and $S^2=I$. Therefore, if we set 
\[
\tilde{T} := \begin{bmatrix}
        O& -I \\
        e^{2i\phi}I& (e^{2i\phi}+1)T
    \end{bmatrix},
\]
 then we have
\begin{align}
    U_\tau B 
    &=
    U_\tau [K^* \,\, SK^*] \notag \\
    &=
    [e^{2i\phi}SK^* \,\, (e^{2i\phi}+1)SK^*T-SK^*] \notag \\
    &=
    [K^* \,\, SK^*]
    \begin{bmatrix}
        O& -I \\
        e^{2i\phi}I& (e^{2i\phi}+1)T
    \end{bmatrix} \notag \\
    &=
    B \tilde{T}.\label{UM}
\end{align}
We consider two cases depending on whether an eigenvector $\psi \in \ker(U_\tau-\sigma I)$ is located in $\mathcal{L}= \operatorname{Im}B$ or in its orthogonal complement $\mathcal{L}^{\perp}$.

\medskip
\noindent
\textbf{Case 1.} $\psi \in \mathcal{L} \cap \ker(U_{\tau}-\sigma I)$.

\noindent
In this case, there exists $\psi'$ such that $\psi = B\psi'$. Then
\begin{align}\label{smt1}
U_\tau B\psi'=\sigma B\psi' .
\end{align}
On the other hand, 
\begin{align*}
U_\tau B\psi' = B \tilde{T}\psi'
\end{align*}
from \eqref{UM}.
Therefore,

\begin{align*}
    &B \tilde{T}\psi' = \sigma B\psi' \\
    \Longleftrightarrow \ & 
    (\tilde{T}-\sigma I)\psi' \in \ker B \\
    \Longleftrightarrow \ 
    &
    (\tilde{T}-\sigma I)\psi' \in \ker (\tilde{T}^2 - I) \\
    \Longleftrightarrow \ 
    &
    \psi' \in \ker \big((\tilde{T}^2 - I)(\tilde{T}-\sigma I)\big),
\end{align*}
where the second equivalence follows from Lemma~\ref{kerM}. 
Hence, Lemma~\ref{Mphi} implies that
\[
\ker(U_\tau-\sigma I)\cap \mathcal{L} =
\begin{cases}
            \{ B\psi' \mid \psi' \in \ker(\tilde{T}-\sigma I) \}&
             \sigma \neq \pm 1, \\
             \Big\{ B\psi' \mid \psi' \in \ker\Big((\tilde{T}-I)^2\Big) \Big\}
             &
             \sigma = 1, \\
             \left\{B\psi' \mid \psi' \in \ker\Big((\tilde{T}+I)^2\Big)\right\}   &
             \sigma = -1. 
        \end{cases}
\]
First, we consider $\sigma = \pm 1$.
By Lemma~\ref{ker1}, we have 
\[
\ker\left((\tilde{T}\pm I)^2\right)=\ker(\tilde{T}\pm I).
\]
Moreover, 
by Lemma~\ref{kerM},
\[\ker B= \ker(\tilde{T}^2 - 1) 
\supset 
\ker(\tilde{T}\pm I),\]
which implies that
\[ B
    \mathbf{f} =0 \quad (\mathbf{f} \in \ker (\tilde{T}\pm I)).\]
Therefore, we obtain
\begin{align*}
\dim \left( \ker(U_\tau - \sigma I) \cap \mathcal{L}\right)
&=
0.
\end{align*}
Hence, we consider  $\sigma \neq \pm 1$. For $\sigma_T \in \Spec(T)$, we have 
\[
    \dim \ker (T-\sigma_T I) 
    = 
    \dim \left(\ker (U_{\tau}-\sigma I)\cap \mathcal{L} \right),
\]
from Lemma~\ref{dimker}. Moreover, from Lemma~\ref{kerlambda}, we have
 \[
 \ker (U_\tau|_{\mathcal{L}} - \sigma I)=
    \left\{
    B\begin{bmatrix}
        f \\
        -\sigma f
    \end{bmatrix} \mid f \in \ker \Big(T-\frac{e^{2i\phi}\sigma^{-1}+\sigma}{1+e^{2i\phi}} I\Big) 
    \right\}.
    \]
and then $\sigma_T \in \Spec(T)$ satisfy
\[ \sigma_T=\frac{e^{2i\phi}\sigma^{-1}+\sigma}{e^{2i\phi}+1},
    \] 
solving the above equation for $\sigma$, we obtain 
\[
\sigma=e^{i\{-\phi\pm \arccos{(\sigma_T\cos{\phi})}\}}
\]
Noting that $\sigma\neq\pm1$, we have 
\[
\sigma_T=\pm1 \ \Longrightarrow \ 
\sigma= \pm e^{-2i\phi}.
\]
Thus, we obtain the desired expression.

\medskip
\noindent
\textbf{Case 2.} $\psi \in \mathcal{L}^{\perp} \cap \ker (U_{\tau} - \sigma I)$.

\noindent
Here, we show that 
\[
\ker (U_\tau-\sigma I) \cap \mathcal{L}^{\perp}=\begin{cases}
    \ker K \cap \ker (S+ I) & \sigma= 1, \\
    \ker K \cap \ker (S- I) & \sigma=- 1, \\
    \{0\} & otherwise
\end{cases}
\]
by proving both inclusions.

($\subset$) 
From Lemma~\ref{perp}, we have 
\begin{align}\label{ulk}
\ker (U_\tau-\sigma I) \cap \mathcal{L}^{\perp} \subset \ker K.
\end{align}
Let $\psi \in \ker (U_\tau-\sigma I) \cap \mathcal{L}^{\perp}$.
Since $\psi \in \ker (U_{\tau}-\sigma I) $,  we have
\[
U_{\tau}\psi=\sigma \psi.
\]
Moreover, since $\psi \in \mathcal{L}^{\perp}
    =\ker K \,\cap \, \ker KS$ from Lemma~\ref{perp}, we have
\begin{align*}
U_{\tau}\psi &= SC_{\tau}\psi \\
&= S(e^{2i\phi}K^*K-I)\psi \\
&=
- S\psi,
\end{align*}
where the second equality follows from \eqref{coin}. Therefore, 
\begin{align*}
& \ S\psi=-\sigma\psi \\
\Longleftrightarrow
& \ \psi \in \ker (S+\sigma I). 
\end{align*}
On the other hand, since $S^2=I$, the eigenvalues of $S$ are only $\pm 1$. Hence, 
\begin{align}\label{sls}
\psi \in \ker (S+\sigma I)=\begin{cases}
    \ker (S+ I) & \sigma = 1, \\
    \ker (S- I) & \sigma = -1, \\
    \{0\} & otherwise.
\end{cases}
\end{align}
From \eqref{ulk} and \eqref{sls}, we obtain
\[
\ker (U_\tau-\sigma I) \cap \mathcal{L}^{\perp}=\begin{cases}
    \ker K \cap \ker (S+ I) & \sigma= 1, \\
    \ker K \cap \ker (S- I) & \sigma=- 1, \\
    \{0\} & otherwise.
\end{cases}
\]

($\supset$) Conversely, let $\psi \in \ker K \cap \ker (S\pm I)$. Then, 
\begin{align*}
    U_\tau\psi &= SC_\tau\psi \\
    &=
    S(e^{2i\phi}K^*K-I)\psi \\
    &=
    \pm \psi.
\end{align*}
Therefore, 
\[
\psi \in \ker (U_{\tau}\mp I).
\]
On the other hand, from $\psi \in \ker K$, 
\[
KS\psi= \mp K\psi =0.
\]
Therefore,
\[
\psi \in \ker K \cap \ker KS = \mathcal{L}^{\perp}
\]
by Lemma~\ref{perp}. Thus, the following holds. 
\[
\ker (U_\tau-\sigma I) \cap \mathcal{L}^{\perp}=\begin{cases}
    \ker K \cap \ker (S+ I) & \sigma= 1, \\
    \ker K \cap \ker (S- I) & \sigma=- 1, \\
    \{0\} & otherwise.
\end{cases}
\]
Therefore, from Lemma~\ref{GSMT}, we obtain the desired expression.
\end{proof}

\end{document}